\documentclass[12pt]{amsart}
\usepackage{amssymb}
\usepackage{dsfont}
\usepackage{amsbsy}
\usepackage{amsmath}
\usepackage{mathtools}
\usepackage[colorlinks,linkcolor=blue,citecolor=blue,pagebackref,hyperfootnotes=false]{hyperref}

\makeatletter
\renewcommand{\subsection}{\@startsection{subsection}{2}{\z@}{.5\linespacing\@plus.7\linespacing}{.25\linespacing}{\normalfont\normalsize\bfseries\raggedright}}
\makeatother

\hypersetup{pdftitle={A solution to the covariogram problem in \unichar{"211D}\unichar{"00B3}},
  pdfauthor={Yude Liu, Xinbao Lu, Qiang Sun, Kaiwen Yang}}

\newtheorem{theorem}{Theorem}[section]
\newtheorem{lemma}[theorem]{Lemma}
\allowdisplaybreaks
\numberwithin{equation}{section}
\newcommand{\R}{\mathbb R}
\newcommand{\C}{\mathbb C}
\newcommand{\HH}{\mathcal H}
\newcommand{\ind}{\mathds{1}}
\newcommand{\supp}{\operatorname{supp}}
\newcommand{\inter}{\operatorname{int}}
\newcommand{\epi}{\operatorname{epi}}
\newcommand{\dom}{\operatorname{dom}}
\renewcommand{\Re}{\operatorname{Re}}
\renewcommand{\Im}{\operatorname{Im}}
\DeclareMathOperator{\dist}{dist}
\DeclareMathOperator{\diam}{diam}
\DeclareMathOperator{\vol}{vol}
\begin{document}
\begin{center}
{\Large\bfseries A solution to the covariogram problem in $\R^3$}
\end{center}

\vskip 20pt

\begin{center}
{{\bfseries Yude~~Liu\textsuperscript{1}\quad\quad Xinbao~~Lu\textsuperscript{2}\quad\quad Qiang~~Sun\textsuperscript{3}\quad\quad Kaiwen~~Yang\textsuperscript{2}}\\[6pt]
\small{\textsuperscript{1}School of Mathematical Sciences, Fudan University, Shanghai, 200433, China\\
\textsuperscript{2}School of Mathematical Sciences, Key Laboratory of Intelligent Computing and Applications (Tongji University), Ministry of Education, Tongji University, Shanghai, 200092, China\\
\textsuperscript{3}Shanghai Center for Mathematical Sciences, Fudan University, Shanghai, 200438, China}}
\end{center}

\vskip 10pt

\footnotetext{E-mail addresses: \begin{tabular}[t]{@{}l@{}}liuyude@fudan.edu.cn; xinbaolu@tongji.edu.cn; sunqiang@fudan.edu.cn;\\yangkaiwen@tongji.edu.cn.\end{tabular}}
\footnotetext{Research of the first author is supported by China Postdoctoral Science Foundation No.~2025M773080. Research of the second author is supported by NSFC No.~12501078. Research of the third author is supported by China Postdoctoral Science Foundation No. 2025M783084 and China National Postdoctoral Program for Innovative Talents No.~BX20250071.}

\begin{center}
\begin{minipage}{15cm}
{\bfseries Abstract} In 1986, Matheron asked whether a convex body $K$ in $\R^n$ is determined by its covariogram $g_K(x)=\mathrm{vol}_n(K\cap(K+x))$ up to translation and reflection in a point. Bianchi constructed counterexamples for $n\geqslant4$ in 2005, and Averkov and Bianchi answered this question affirmatively for $n=2$ in 2009. In this article, we give an affirmative answer for the remaining case $n=3$.

\end{minipage}
\end{center}

\vskip 25pt
\section{\bf Introduction}\label{sec:introduction}
\vskip 5pt
The setting of this article is the $n$-dimensional Euclidean space $\R^n$, $n\geqslant2$. A \emph{convex body} in $\R^n$ is a compact convex set with nonempty interior. Denote by $\mathcal K^n$ the class of convex bodies in $\R^n$. The indicator function of a measurable set $A$ is denoted by $\ind_A$. Write $\mathrm{vol}_i$ for the $i$-dimensional volume, i.e., the $i$-dimensional Lebesgue measure;  $\mathrm{vol}_n$ is briefly written as $V$.

The \emph{covariogram} of $K\in\mathcal K^n$ is defined by
\[
 g_K(x)=V\bigl(K\cap(K+x)\bigr),\qquad\text{for }x\in\R^n.
\]
Clearly, $g_{-K+a}=g_{K+a}=g_K$ for $a\in\R^n$. Matheron~\cite[Section~4.3]{MatheronBook} studied the covariogram in his book on random sets and integral geometry. In 1986, Matheron~\cite[p.~20]{Matheron} conjectured an affirmative answer to the following question for $n=2$.

\noindent\textbf{Covariogram problem.} \emph{Let $K,L\in\mathcal K^n$. If $g_K=g_L$, must $L=K+a$ or $L=-K+a$ for some $a\in\R^n$?}

The covariogram problem admits several equivalent formulations (see, e.g., Averkov and Bianchi~\cite[Remark~5.5]{AverkovBianchi}). By an observation of Matheron~\cite[p.~86]{MatheronBook} (see also Nagel~\cite{Nagel}), it amounts to determining a convex body from its chord length distributions in all directions. In probability theory, Adler and Pyke~\cite{AdlerPyke} posed the equivalent problem of determining a convex body $K$ from the distribution of $X-Y$, where $X$ and $Y$ are independent random points uniformly distributed in $K$.

Moreover, since $g_K=\ind_K*\ind_{-K}$, we have
\[
 \widehat g_K(\xi)=|\widehat{\ind}_K(\xi)|^2,\qquad\text{for }\xi\in\R^n.
\]
Thus the covariogram problem is equivalent to determining $\ind_K$ from $|\widehat{\ind}_K|$, a special case of the phase retrieval problem in Fourier analysis. In all three problems, uniqueness is understood up to translation and reflection in a point. For a survey of the covariogram problem, see Bianchi~\cite{BianchiSurvey}.

The covariogram determines every centrally symmetric convex body up to translation (see, e.g., Bianchi~\cite[Section~1]{BianchiCounterexamples}). Goodey, Schneider and Weil~\cite[p.~87]{GoodeySchneiderWeil} proved that for $n\geqslant3$, a simplicial polytope $P$ in general relative position with respect to $-P$ is determined by its covariogram up to translation and reflection in a point. Their results also imply uniqueness for most convex bodies in the sense of Baire category. In fact, Averkov and Bianchi~\cite[Theorem~4~(i)]{AverkovBianchiRestricted} showed that in every dimension, most convex bodies $K$ are determined by the restriction of $g_K$ to a neighborhood of $\partial(K-K)$.

For $n=2$, Nagel~\cite{Nagel} proved Matheron's conjecture for convex polygons (see also Bianchi~\cite{BianchiPolygons} for a shorter proof). Bianchi, Segala and Vol\v{c}i\v{c}~\cite{BianchiSegalaVolcic} proved the conjecture for convex bodies of class $C^2_+$, where $C^k_+$ denotes the class of convex bodies with $C^k$ boundary and everywhere positive Gauss curvature. Bianchi~\cite[Theorem~1.1]{BianchiCounterexamples} reduced the problem to strictly convex bodies with $C^1$ boundary. Averkov and Bianchi~\cite{AverkovBianchi} subsequently settled this case, completing the proof of Matheron's conjecture.

For $n\geqslant4$, Bianchi~\cite[Theorem~1.2]{BianchiCounterexamples} constructed the following counterexamples. Write $n=n_1+n_2$ with $n_1,n_2\geqslant2$, and let $K_i\in\mathcal K^{n_i}$, $i=1,2$, be noncentrally symmetric. Then for $x\in\R^{n_1}$ and $y\in\R^{n_2}$,
\[
 g_{K_1\times K_2}(x,y)=g_{K_1}(x)g_{K_2}(y)=g_{K_1\times(-K_2)}(x,y).
\]
However, $K_1\times(-K_2)$ is a translate of neither $K_1\times K_2$ nor $-(K_1\times K_2)$.

For the remaining case $n=3$, Bianchi~\cite{BianchiPolytopes} proved that the covariogram determines every convex polytope among all convex bodies. He~\cite[Problem~5]{BianchiProblems} also asked whether uniqueness holds within the class $C^2_+$ and subsequently used the Fourier--Laplace transform to establish uniqueness within the class $C^9_+$~\cite[Theorem~1.1]{BianchiSmooth}.

In this article, we give an affirmative answer to the covariogram problem in $\R^3$.

\begin{theorem}\label{thm:main}
Let $K,L\in\mathcal K^3$. If $g_K=g_L$, then $L=K+a$ or $L=-K+a$ for some $a\in\R^3$.
\end{theorem}

Combining the results of Bianchi~\cite{BianchiCounterexamples} and Averkov and Bianchi~\cite{AverkovBianchi} with Theorem~\ref{thm:main}, we conclude that the covariogram determines every convex body in $\R^n$ up to translation and reflection in a point if and only if $n\leqslant3$.

This article is organized as follows. Section~\ref{sec:preliminaries} contains some preliminaries on convex bodies and Fourier--Laplace transforms. In Section~\ref{sec:fields}, we use Fourier factorization to construct vector fields for convex bodies with the same covariogram. These vector fields are used in Section~\ref{sec:odd-part} to compare the odd parts of the surface area measures of such bodies in $\R^3$. Finally, Theorem~\ref{thm:main} is proved in Section~\ref{sec:global-orientation}.

\vskip 25pt
\section{\bf Preliminaries}\label{sec:preliminaries}
\vskip 5pt
\subsection{Basics of convex bodies}
For quick reference, we collect some basic facts on convex bodies. Good references are the books by Gardner~\cite{Gardner}, Gruber~\cite{Gruber}, Hug and Weil~\cite{HugWeil} and Schneider~\cite{Schneider}.

As usual, $x\cdot y$ denotes the standard inner product of $x$ and $y$, and $|x|$ denotes the standard
Euclidean norm of $x$ in $\mathbb{R}^n$. Write
$\mathbb{S}^{n-1}=\{x\in\mathbb{R}^n:|x|=1\}$ for the boundary of the Euclidean unit ball $B^n$ in $\mathbb{R}^n$. The volume of $B^n$ is $\omega_n=\frac{\pi^{\frac{n}{2}}}{\Gamma(1+\frac{n}{2})}$.

Write $\HH^k$ for the $k$-dimensional Hausdorff measure. For a linear subspace $E$, write $K|E$ for the orthogonal projection of $K$ onto $E$.

For nonempty compact convex sets $E_j,E\subseteq\R^n$, write $E_j\to E$ if
\[
 \sup_{x\in\R^n}\bigl|\dist(x,E_j)-\dist(x,E)\bigr|\to0
 \qquad\text{as }j\to\infty.
\]
For nonempty closed convex sets $E_j,E\subseteq\R^n$, write $E_j\to E$ locally if, for each $r>0$,
\[
 \sup_{|x|\leqslant r}\bigl|\dist(x,E_j)-\dist(x,E)\bigr|\to0
 \qquad\text{as }j\to\infty.
\]

For $K\in\mathcal K^n$, its \emph{support function} $h_K:\R^n\to\R$ is defined by
\[
 h_K(x)=\max\{x\cdot y:y\in K\},\qquad\text{for }x\in\R^n.
\]
For $u\in\R^n\setminus\{0\}$, the \emph{support set} of $K$ in the direction $u$ is defined by
\[
 F_K(u)=\{x\in K:x\cdot u=h_K(u)\}.
\]

For $K\in\mathcal K^n$, the \emph{difference body} of $K$ is $K-K=\{x-y:x,y\in K\}$. Then $h_{K-K}(u)=h_K(u)+h_K(-u)$ for $u\in\R^n$.
By the definition of $g_K$, $g_K(0)=V(K)$ and
\[
 \supp g_K=\overline{\{g_K>0\}}=\overline{\inter K-\inter K}=K-K.
\]

The \emph{surface area measure} $S_K$ of $K\in\mathcal{K}^n$ is a finite Borel measure on $\mathbb{S}^{n-1}$, defined for  Borel sets $\omega\subseteq\mathbb{S}^{n-1}$ by
$S_K(\omega)=\mathcal{H}^{n-1}(\nu_K^{-1}(\omega)),$
where $\nu_K:\partial'K\to\mathbb{S}^{n-1}$ is the Gauss map of $K$, defined on $\partial'K$, the set of points of $\partial K$ that have a unique outer unit normal. Recall that  $\mathcal{H}^{n-1}(\partial K\setminus\partial'K)=0$. See, e.g.,~\cite[p.~84]{Schneider} for details.

For a function $f:\mathbb S^{n-1}\to\R$ and a finite signed Borel measure $\mu$ on $\mathbb S^{n-1}$, define their even and odd parts by
\begin{align*}
 f^{\mathrm e}(u)&=\frac{f(u)+f(-u)}{2}, &
 f^{\mathrm o}(u)&=\frac{f(u)-f(-u)}{2},
 &&\text{for }u\in\mathbb S^{n-1},\\
 \mu^{\mathrm e}(\omega)&=\frac{\mu(\omega)+\mu(-\omega)}{2}, &
 \mu^{\mathrm o}(\omega)&=\frac{\mu(\omega)-\mu(-\omega)}{2},
 &&\text{for Borel sets }\omega\subseteq\mathbb S^{n-1}.
\end{align*}
For a signed or vector-valued Borel measure $\mu$, write $|\mu|$ for its total variation measure.

\begin{lemma}\label{lem:invariants}
Let $K,L\in\mathcal K^n$ satisfy $g_K=g_L$. Then $S_K^{\mathrm e}=S_L^{\mathrm e}$. Moreover, $L$ is a translate of $K$ if and only if $S_L^{\mathrm o}=S_K^{\mathrm o}$, and a translate of $-K$ if and only if $S_L^{\mathrm o}=-S_K^{\mathrm o}$.
\end{lemma}
\begin{proof}
By Matheron's directional derivative formula and Cauchy's projection formula~\cite[(10.1) and (5.78)]{Schneider}, for $u\in\mathbb S^{n-1}$, we have
\[
 \lim_{t\to 0^+}\frac{g_K(0)-g_K(tu)}{t}
 =\vol_{n-1}(K|u^\perp)
 =\frac12\int_{\mathbb S^{n-1}}|u\cdot v|\,dS_K^{\mathrm e}(v).
\]
Since $g_K=g_L$, injectivity of the cosine transform on even measures~\cite[Theorem~3.5.4]{Schneider} implies $S_K^{\mathrm e}=S_L^{\mathrm e}$. By Minkowski's uniqueness theorem~\cite[Theorem~8.1.1]{Schneider},
\[
 S_L^{\mathrm o}=S_K^{\mathrm o}
 \quad\Longleftrightarrow\quad S_L=S_K
 \quad\Longleftrightarrow\quad L=K+a\ \text{for some }a\in\R^n .
\]
Since $g_{-K}=g_K$ and $S_{-K}^{\mathrm o}=-S_K^{\mathrm o}$, the last assertion follows by replacing $K$ by $-K$.
\end{proof}

\subsection{Fourier--Laplace transforms}\label{sec:fourier}
We recall basic facts on Fourier--Laplace transforms and entire functions. Standard references are the books by H\"ormander~\cite[Chapter~VII]{Hormander} and Levin~\cite[Part~I]{Levin}, respectively.

We extend the inner product on $\R^n$ bilinearly to $\C^n$ and write $|\zeta|=(\zeta\cdot\bar\zeta)^{\frac12}$ for the Euclidean norm of $\zeta\in\C^n$. The \emph{Fourier--Laplace transform} of a compactly supported function $f\in L^1(\R^n)$ is the entire function defined by
\[
 \widehat f(\zeta)=\int_{\R^n}e^{-i\zeta\cdot x}f(x)\,dx,\qquad\text{for }\zeta\in\C^n.
\]
If, in addition, $f\in L^2(\R^n)$, then Plancherel's identity applied to $x\mapsto e^{\eta\cdot x}f(x)$ gives
\begin{equation}\label{eq:shifted-plancherel}
 \frac{1}{(2\pi)^n}\int_{\R^n}|\widehat f(\xi+i\eta)|^2\,d\xi
 =\int_{\R^n}e^{2\eta\cdot x}|f(x)|^2\,dx,\qquad\text{for }\eta\in\R^n.
\end{equation}

For compactly supported $f,g\in L^1(\R^n)$, the convolution and reflection formulas read
\[
 \widehat{f*g}(\zeta)=\widehat f(\zeta)\widehat g(\zeta),\qquad
 \widehat{f(-\cdot)}(\zeta)=\widehat f(-\zeta),\qquad\text{for }\zeta\in\C^n.
\]
Note that for $K\in\mathcal K^n$,
\begin{align*}
 g_K(x)&=V\bigl(K\cap(K+x)\bigr)
 =\int_K\ind_K(y-x)\,dy\\
 &=\int_{\R^n}\ind_K(y)\ind_{-K}(x-y)\,dy
 =(\ind_K*\ind_{-K})(x),\qquad\text{for }x\in\R^n.
\end{align*}
Thus
\[
 \widehat g_K(\zeta)=\widehat{\ind}_K(\zeta)\widehat{\ind}_{-K}(\zeta)
 =\widehat{\ind}_K(\zeta)\widehat{\ind}_K(-\zeta),\qquad\text{for }\zeta\in\C^n.
\]

Write $Z_K(\eta)=\widehat{\ind}_K(i\eta)$ for $\eta\in\R^n$. Then $Z_K(\eta)=\int_K e^{\eta\cdot x}\,dx>0$.
For $\xi,\eta\in\R^n$, since $\eta\cdot x\leqslant h_K(\eta)$ for $x\in K$, it follows that
\begin{equation}\label{eq:laplace-bound}
 \bigl|\widehat{\ind}_K(\xi+i\eta)\bigr|
 =\left|\int_K e^{-i\xi\cdot x}e^{\eta\cdot x}\,dx\right|
 \leqslant\int_K e^{\eta\cdot x}\,dx
 =Z_K(\eta)\leqslant V(K)e^{h_K(\eta)}.
\end{equation}
Since $Z_K(r\eta)^{\frac{1}{r}}=\lVert e^{\eta\cdot x}\rVert_{L^r(K)}$ for $r\geqslant1$, we have
\begin{equation}\label{eq:laplace-support}
 \lim_{r\to\infty}\frac{\log Z_K(r\eta)}{r}
 =\log\bigl\|e^{\eta\cdot x}\bigr\|_{L^\infty(K)}
 =h_K(\eta),\qquad\text{for }\eta\in\R^n.
\end{equation}

An entire function $F$ on $\C^n$ is \emph{Hermitian} if $F(-\bar\zeta)=\overline{F(\zeta)}$ for $\zeta\in\C^n$. Note that $\widehat f$ is Hermitian whenever $f$ is real-valued.

An entire function $F$ is of \emph{order at most one} if, for every $\varepsilon>0$, $|F(\zeta)|\leqslant e^{|\zeta|^{1+\varepsilon}}$ for sufficiently large $|\zeta|$. It has \emph{finite exponential type} if there exist $a,b>0$ such that $|F(\zeta)|\leqslant be^{a|\zeta|}$ for all $\zeta\in\C^n$. The exponential type of $F$ is the infimum of such $a$.

Let $F\not\equiv0$ be entire on $\C^n$. The irreducible components $H$ of $\{F=0\}$ are analytic hypersurfaces. The \emph{zero divisor} of $F$ is the locally finite formal sum $\operatorname{div}F=\sum_H m_H[H]$, where $m_H$ is the order of vanishing of $F$ along $H$ and $[H]$ denotes the divisor consisting of $H$ with multiplicity one.

The coefficients $m_H$ of the zero divisor are positive integers. More generally, a divisor is a locally finite formal sum $D=\sum_H a_H[H]$ with $a_H\in\mathbb Z$, and its support is $\supp D=\bigcup_{a_H\ne0}H$. Addition of divisors is defined by
\[
 \sum_H a_H[H]+\sum_H b_H[H]=\sum_H(a_H+b_H)[H],
\]
with multiplicity zero assigned to an absent component. The notation $\sum_H a_H[H]\leqslant\sum_H b_H[H]$ means that $a_H\leqslant b_H$ for every $H$.

For example, in $\C^2$, let $F(\zeta_1,\zeta_2)=(1-\zeta_1)^2(1-\zeta_2)$ and write $H_1=\{1\}\times\C$ and $H_2=\C\times\{1\}$. Then
\[
 \{F=0\}=H_1\cup H_2,\qquad \operatorname{div}F=2[H_1]+[H_2].
\]

Let $F,G$ be nonzero entire functions. If their orders of vanishing along an irreducible analytic hypersurface $H$ are $a_H$ and $b_H$, respectively, then $FG$ has order of vanishing $a_H+b_H$ along $H$. Thus $\operatorname{div}(FG)=\operatorname{div}F+\operatorname{div}G$. By local factorization,
\[
 \operatorname{div}F\leqslant\operatorname{div}G
 \quad\Longleftrightarrow\quad
 \frac GF\text{ extends to an entire function}.
\]
For more details on divisors, see~\cite[Section~2.3, pp.~77--78]{Huybrechts}.

Write $B_t=\{\zeta\in\C^n:|\zeta|<t\}$ for $t>0$. For a divisor $D=\sum_H m_H[H]\geqslant0$ with $0\notin\supp D$, the \emph{integrated counting function} is defined by
\[
 N_D(r)=\int_0^r
 \frac{\sum_H m_H\,\HH^{2n-2}(H\cap B_t)}{\omega_{2n-2}\,t^{2n-1}}\,dt,\qquad\text{for }r>0.
\]

For an entire function $F$ on $\C^n$ with $F(0)\ne0$, the Jensen--Lelong formula reads
\begin{equation}\label{eq:jensen-lelong}
 N_{\operatorname{div}F}(r)=\frac{1}{\HH^{2n-1}(\partial B_r)}
 \int_{\partial B_r}\log|F(\zeta)|\,d\HH^{2n-1}(\zeta)-\log|F(0)|,\qquad\text{for }r>0.
\end{equation}
See, e.g.,~\cite[Chapter~III, Section~6, pp.~164--165]{Demailly}.

Let $D$ be a divisor on $\C^n$. An entire function $f$ is a \emph{normalized representative} of $D$ if
\begin{equation}\label{eq:normalized-divisor-jet}
 \operatorname{div}f=D,\qquad f(0)=1,\qquad \nabla f(0)=0.
\end{equation}

\begin{lemma}\label{lem:hermitian-subdivisor-type}
Suppose that $K\in\mathcal K^n$ and a divisor $D$ with $0\leqslant D\leqslant\operatorname{div}\widehat{\ind}_K$ is invariant under the map $\zeta\mapsto-\bar\zeta$. Then $D$ has a unique normalized representative $f_D$ of order at most one. Moreover, $f_D$ is Hermitian and $|f_D(\zeta)|\leqslant e^{c_K|\zeta|}$ for $\zeta\in\C^n$, where $c_K>0$ depends only on $K$.
\end{lemma}
\begin{proof}
\textbf{Step 1.} Construct the normalized representative $f_D$ and prove that it is unique and Hermitian.

Write $R_K=\max_{x\in K}|x|$ and $\Phi=\frac{\widehat{\ind}_K}{V(K)}$. Then $\Phi(0)=\frac{1}{V(K)}\int_K 1\,dx=1$. It follows from $D\leqslant\operatorname{div}\widehat{\ind}_K=\operatorname{div}\Phi$ that $0\notin\supp D$. By \eqref{eq:laplace-bound}, $|\Phi(\zeta)|\leqslant e^{R_K|\zeta|}$. By \eqref{eq:jensen-lelong} and this estimate, we have
\[
 N_D(r)\leqslant N_{\operatorname{div}\Phi}(r)
 =\frac{1}{\HH^{2n-1}(\partial B_r)}\int_{\partial B_r}\log|\Phi(\zeta)|\,d\HH^{2n-1}(\zeta)
 \leqslant R_K r.
\]

Since $D\geqslant0$ and $N_D(r)=O(r)$, there exists an entire function $H$ of order at most one such that $\operatorname{div}H=D$ (see, e.g., Cornalba and Griffiths~\cite[Section~1(d), pp.~5--6]{CornalbaGriffiths}). Moreover, $H(0)\ne0$ since $0\notin\operatorname{supp}D$.

Define
\[
 f_D(\zeta)=\frac{H(\zeta)}{H(0)}
 \exp\Bigl(-\sum_{k=1}^n\frac{\partial_k H(0)}{H(0)}\,\zeta_k\Bigr),\qquad\text{for }\zeta\in\mathbb{C}^n.
\]
Then $f_D(0)=1$ and $\nabla f_D(0)=0$. As the exponential never vanishes, $\operatorname{div}f_D=\operatorname{div}H=D$.

Write $c=\frac{|\nabla H(0)|}{|H(0)|}$ and let $\varepsilon>0$. Since $H$ has order at most one, $|H(\zeta)|\leqslant e^{|\zeta|^{1+\frac{\varepsilon}{2}}}$ for sufficiently large $|\zeta|$. By the Cauchy--Schwarz inequality and this estimate, we have
\[
 |f_D(\zeta)|\leqslant\frac{|H(\zeta)|}{|H(0)|}\,e^{c|\zeta|}
 \leqslant\frac{\exp\!\bigl(|\zeta|^{1+\frac{\varepsilon}{2}}+c|\zeta|\bigr)}{|H(0)|}
 \leqslant e^{|\zeta|^{1+\varepsilon}}
\]
for sufficiently large $|\zeta|$. Thus $f_D$ has order at most one.

Now we prove uniqueness. Let $G$ be another normalized representative of $D$ of order at most one. Since $\operatorname{div}G=\operatorname{div}f_D$, it follows that $\frac{G}{f_D}$ extends to a nowhere-vanishing entire function. Let $\zeta\in\C^n$. As functions of $z\in\C$, $G(z\zeta)$ and $f_D(z\zeta)$ are entire of order at most one and have the same zeros with the same multiplicities. By Hadamard's factorization theorem~\cite[Lecture~4, Theorem~1]{Levin}, there exist $a,b\in\C$ such that $G(z\zeta)=e^{az+b}f_D(z\zeta)$ for $z\in\mathbb{C}$. Since $G(0)=f_D(0)=1$, we have $e^b=1$. Differentiating at $z=0$ and using $\nabla G(0)=\nabla f_D(0)=0$, we obtain $a=0$. Taking $z=1$ yields $G(\zeta)=f_D(\zeta)$.

To see that $f_D$ is Hermitian, consider the entire function $f_D^*(\zeta)=\overline{f_D(-\bar\zeta)}$, which has the same order as $f_D$. Since $D$ is invariant under $\zeta\mapsto-\bar\zeta$, it follows that $\operatorname{div}f_D^*=D$. Moreover, $f_D^*(0)=1$ and $\nabla f_D^*(0)=-\overline{\nabla f_D(0)}=0$. Hence $f_D^*=f_D$ by uniqueness.

\vskip 3pt
\textbf{Step 2.} Derive uniform estimates for the zeros of $\Phi(zu)$.

Fix $u\in\mathbb S^{n-1}$ and define $\varphi(z)=\Phi(zu)$ for $z\in\mathbb{C}$. Then $\varphi(0)=1$ by Step 1. We first show that
\[
 \sum_{\varphi(z_0)=0}\frac{|\Im z_0|}{|z_0|^2}\leqslant R_K.
\]

Write $d=h_K(u)+h_K(-u)$ and $y=\Im z$ for $z\in\mathbb{C}$. By \eqref{eq:laplace-bound} and the positive homogeneity of $h_K$, it follows that
\[
 |e^{idz}\varphi(z)\varphi(-z)|=e^{-dy}|\varphi(z)\varphi(-z)|
 \leqslant e^{-dy+h_K(yu)+h_K(-yu)}=1,\qquad\text{for }y\geqslant0.
\]

We may assume that $\varphi$ has a nonreal zero. Let $\Lambda\neq\emptyset$ consist of finitely many zeros of $\varphi(z)\varphi(-z)$ in the open upper half-plane, counted with multiplicity. Define
\[
 G_\Lambda(z)=e^{idz}\varphi(z)\varphi(-z)\prod_{z_0\in\Lambda}\frac{z-\overline{z_0}}{z-z_0},\qquad\text{for }z\in\C\setminus\Lambda.
\]
Since the zeros of $\varphi(z)\varphi(-z)$ cancel the poles of the rational product, $G_\Lambda$ extends holomorphically across $\Lambda$.

Let $R>\max_{z_0\in\Lambda}|z_0|$. Note that for real $x$, $|x-\overline{z_0}|=|x-z_0|$. By $|e^{idz}\varphi(z)\varphi(-z)|\leqslant1$, it follows that
\begin{align*}
 |G_\Lambda(x)|&=|\varphi(x)\varphi(-x)|\leqslant1,
 &&\text{for }x\in[-R,R],\\
 |G_\Lambda(z)|&\leqslant\prod_{z_0\in\Lambda}\left|\frac{z-\overline{z_0}}{z-z_0}\right|
 \leqslant\prod_{z_0\in\Lambda}\frac{R+|z_0|}{R-|z_0|},
 &&\text{for }|z|=R,\ \Im z\geqslant0.
\end{align*}

Let $y>0$. For $R>y$, the maximum modulus principle applied to $G_\Lambda$ on $D_R=\{z\in\C:|z|<R,\ \Im z>0\}$ yields
\[
 |G_\Lambda(iy)|\leqslant\max_{z\in\partial D_R}|G_\Lambda(z)|
 \leqslant\prod_{z_0\in\Lambda}\frac{R+|z_0|}{R-|z_0|}\to 1\quad\text{as }R\to\infty.
\]
Thus $|G_\Lambda(iy)|^2\leqslant1=|G_\Lambda(0)|^2$.

Near $y=0$, the identity $|iy-\overline{z_0}|^2-|iy-z_0|^2=4y\Im z_0$ yields
\[
 |G_\Lambda(iy)|^2=e^{-2dy}|\varphi(iy)\varphi(-iy)|^2
 \prod_{z_0\in\Lambda}\Big(1+\frac{4y\Im z_0}{|iy-z_0|^2}\Big).
\]
Observe that $|\varphi(iy)\varphi(-iy)|^2$ is even in $y$, so $\frac{d}{dy}|\varphi(iy)\varphi(-iy)|^2\big|_{y=0^+}=0$. Thus
\[
 0\geqslant\left.\frac{d}{dy}|G_\Lambda(iy)|^2\right|_{y=0^+}
 =-2d+4\sum_{z_0\in\Lambda}\frac{\Im z_0}{|z_0|^2}.
\]

Counting zeros with multiplicity and using $h_K(\pm u)\leqslant R_K$, we obtain
\begin{equation}\label{eq:uniform-blaschke-sum}
 \sum_{\varphi(z_0)=0}\frac{|\Im z_0|}{|z_0|^2}
 =\sum_{\substack{\Im z_0>0\\ \varphi(z_0)=0}}\frac{\Im z_0}{|z_0|^2}
 +\sum_{\substack{\Im z_0>0\\ \varphi(-z_0)=0}}\frac{\Im z_0}{|z_0|^2}
 \leqslant\frac{d}{2}\leqslant R_K.
\end{equation}

For $s>0$, let $n(s)$ count the zeros of $\varphi$ in $|z|\leqslant s$, with multiplicity. By the monotonicity of $n$, the one-variable form of \eqref{eq:jensen-lelong} at radius $2s$, and the estimate $|\varphi(z)|\leqslant e^{R_K|z|}$ from Step 1, we have
\begin{equation}\label{eq:uniform-zero-count}
 n(s)\log 2
 \leqslant\int_s^{2s}\frac{n(r)}{r}\,dr
 \leqslant\int_0^{2s}\frac{n(r)}{r}\,dr
 =\frac{1}{2\pi}\int_0^{2\pi}\log|\varphi(2se^{i\theta})|\,d\theta
 \leqslant 2R_K s.
\end{equation}

\textbf{Step 3.} Prove that there exists a constant $c_K>0$ depending only on $K$ such that $|f_D(\zeta)|\leqslant e^{c_K|\zeta|}$ for $\zeta\in\C^n$.

Fix $u\in\mathbb S^{n-1}$ and define $\psi(z)=f_D(zu)$ for $z\in\C$. Since $\operatorname{div}f_D\leqslant\operatorname{div}\Phi$, it follows that $\tfrac{\Phi}{f_D}$ is entire. Thus $\varphi(z)=\Phi(zu)=\psi(z)(\tfrac{\Phi}{f_D})(zu)$, and hence $\operatorname{div}\psi\leqslant\operatorname{div}\varphi$.

By Step 1, $\psi$ has order at most one. Since $\psi(0)=1$, Hadamard's factorization theorem yields
\begin{equation}\label{eq:slice-hadamard-product}
 \psi(z)=e^{bz}\prod_{\psi(z_0)=0}\left(1-\frac{z}{z_0}\right)e^{\frac{z}{z_0}}
\end{equation}
for some $b\in\C$. Differentiating at $z=0$ and using \eqref{eq:normalized-divisor-jet}, we have
\[
 b=\psi'(0)=u\cdot\nabla f_D(0)=0.
\]

Since $\psi(-\bar z)=\overline{\psi(z)}$ by Step 1, it follows from \eqref{eq:slice-hadamard-product} that
\begin{equation}\label{eq:slice-modulus-product}
 |\psi(z)|^2=|\psi(z)|\,|\psi(-\bar z)|
 =\prod_{\psi(z_0)=0}\left|\bigl(1-\frac{z}{z_0}\bigr)e^{\frac{z}{z_0}}
 \bigl(1+\frac{z}{\overline{z_0}}\bigr)e^{-\frac{z}{\overline{z_0}}}\right|.
\end{equation}
For $z\ne0$, write $r=|z|$. Since $1+s+t\leqslant(1+s)e^t$ for $s,t\geqslant0$, we have
\begin{equation}\label{eq:slice-factor-estimate}
\begin{aligned}
 \left|\bigl(1-\frac{z}{z_0}\bigr)\bigl(1+\frac{z}{\overline{z_0}}\bigr)
 e^{\frac{z}{z_0}-\frac{z}{\overline{z_0}}}\right|
 &=\left|1+\frac{2iz\Im z_0-z^2}{|z_0|^2}\right|
 \exp\!\Bigl(\frac{2\Im z\,\Im z_0}{|z_0|^2}\Bigr)\\
 &\leqslant\Bigl(1+\frac{r^2}{|z_0|^2}\Bigr)
 \exp\!\Bigl(\frac{4r|\Im z_0|}{|z_0|^2}\Bigr).
\end{aligned}
\end{equation}

Applying \eqref{eq:slice-factor-estimate} to \eqref{eq:slice-modulus-product} and using $\operatorname{div}\psi\leqslant\operatorname{div}\varphi$ and \eqref{eq:uniform-blaschke-sum}, we have for $\psi(z)\ne0$
\begin{align*}
 \log|\psi(z)|&\leqslant 2r\sum_{\psi(z_0)=0}\frac{|\Im z_0|}{|z_0|^2}
 +\frac12\sum_{\psi(z_0)=0}\log\Bigl(1+\frac{r^2}{|z_0|^2}\Bigr)\\
 &\leqslant 2R_K r+\frac12\sum_{\varphi(z_0)=0}\log\Bigl(1+\frac{r^2}{|z_0|^2}\Bigr).
\end{align*}
By Fubini's theorem and \eqref{eq:uniform-zero-count},
\begin{align*}
 \frac12\sum_{\varphi(z_0)=0}\log\Bigl(1+\frac{r^2}{|z_0|^2}\Bigr)
 &=\sum_{\varphi(z_0)=0}\int_{|z_0|}^\infty\frac{r^2}{s(s^2+r^2)}\,ds
 =\int_0^\infty\frac{r^2 n(s)}{s(s^2+r^2)}\,ds\\
 &\leqslant\frac{2R_K}{\log 2}\int_0^\infty\frac{r^2}{s^2+r^2}\,ds
 =\frac{\pi R_K}{\log 2}\,r.
\end{align*}
Thus
\[
 \log|f_D(zu)|=\log|\psi(z)|\leqslant 2R_K r+\frac{\pi R_K}{\log 2}\,r=:C_Kr.
\]
Since $\psi(0)=1$, the estimate $|\psi(z)|\leqslant e^{C_K|z|}$ holds for $z\in\C$. As $u\in\mathbb S^{n-1}$ was arbitrary, it follows that
\begin{equation}\label{eq:real-direction-growth}
 |f_D(zx)|\leqslant e^{C_K|z||x|},\qquad\text{for }z\in\C,\ x\in\R^n.
\end{equation}

For $\zeta\in\C^n$,
\[
 \zeta+s^2\bar\zeta=s(\bar s\zeta+s\bar\zeta)=2s\Re(\bar s\zeta),\qquad\text{for }|s|=1.
\]
Applying the maximum modulus principle to $s\mapsto f_D(\zeta+s^2\bar\zeta)$ on $|s|<1$ and using \eqref{eq:real-direction-growth}, we have
\[
 |f_D(\zeta)|\leqslant\max_{|s|=1}|f_D(\zeta+s^2\bar\zeta)|\leqslant\max_{|s|=1}e^{2C_K|\Re(\bar s\zeta)|}\leqslant e^{2C_K|\zeta|},
\]
as desired.
\end{proof}

\vskip 25pt
\section{\bf Vector fields from Fourier factorization}\label{sec:fields}
\vskip 5pt
For a function $F$ on $\C^n$, write $F^-(\zeta)=F(-\zeta)$ for $\zeta\in\C^n$. In an $L^2$ space with inner product $\langle\cdot,\cdot\rangle$, write $f_j\rightharpoonup f$ if $f_j$ converges weakly to $f$, that is, if $\langle f_j,\varphi\rangle\to\langle f,\varphi\rangle$ for each $\varphi$ in that space.

\begin{lemma}\label{prop:factor}
Suppose that $K,L\in\mathcal K^n$ satisfy $g_K=g_L$.

\noindent(i) There exist Hermitian entire functions $\alpha,\beta$ on $\C^n$ of finite exponential type such that
\begin{equation}\label{eq:factorization}
 \widehat{\ind}_K=\alpha\beta,\qquad \widehat{\ind}_L=\alpha\beta^-,\qquad \alpha(0)=1.
\end{equation}

\noindent(ii) For each $\theta\in\R^n$, there exist $p_\theta,q_\theta\in L^2(\R^n;\R)$, supported in $K$ and $L$, respectively, such that, for $\zeta\in\C^n$,
\begin{equation}\label{eq:families}
 \widehat p_\theta(\zeta)=\alpha(\zeta+i\theta)\beta(\zeta-i\theta),\qquad
 \widehat q_\theta(\zeta)=\alpha(\zeta+i\theta)\beta(-\zeta+i\theta).
\end{equation}
In particular, $p_0=\ind_K$ and $q_0=\ind_L$. Moreover, for $\eta,\theta\in\R^n$,
\begin{equation}\label{eq:weighted-squares}
 \int_K e^{2\eta\cdot x} p_\theta(x)^2\,dx
 =\int_L e^{2\theta\cdot x} q_\eta(x)^2\,dx.
\end{equation}

\noindent(iii) There exist $X_K,X_L\in L^2(\R^n;\R^n)$, supported in $K$ and $L$, respectively, such that for each $u\in\R^n$,
\[
 \frac{p_{su}-p_0}{s}\rightharpoonup u\cdot X_K,\quad
 \frac{q_{su}-q_0}{s}\rightharpoonup u\cdot X_L
 \quad\text{in }L^2(\R^n),\quad\text{as }s\to0.
\]
\end{lemma}
\begin{proof}
\textbf{(i)} Write $F=\widehat{\ind}_K$ and $G=\widehat{\ind}_L$. Since $FF^-=\widehat g_K=\widehat g_L=GG^-$, it follows that
\begin{equation}\label{eq:divisor-reflection}
 \operatorname{div}F-\operatorname{div}G=\operatorname{div}(G^-)-\operatorname{div}(F^-).
\end{equation}
Write $\operatorname{div}F=\sum_H a_H[H]$ and $\operatorname{div}G=\sum_H b_H[H]$. With $-H=\{-\zeta:\zeta\in H\}$, define
\begin{align*}
 D&=\sum_H\min\{a_H,b_H\}[H],\\
 E&=\sum_H\max\{a_H-b_H,0\}[H],\\
 E^-&=\sum_H\max\{a_H-b_H,0\}[-H].
\end{align*}
Then $\operatorname{div}F=D+E$, and $\operatorname{div}G=D+E^-$ by \eqref{eq:divisor-reflection}.
By Hermitian symmetry, $a_{H'}=a_H$ and $b_{H'}=b_H$ for $H'=\{-\bar\zeta:\zeta\in H\}$, and hence $D$ and $E$ are invariant under the map $\zeta\mapsto-\bar\zeta$. Since $0\leqslant D,E\leqslant\operatorname{div}F$, Lemma~\ref{lem:hermitian-subdivisor-type} implies that there exist normalized Hermitian representatives $f_D$ of $D$ and $f_E$ of $E$, both of finite exponential type.

Let $x_K$ and $x_L$ denote the centroids of $K$ and $L$, respectively. Then
\begin{align*}
 F(0)&=\widehat{\ind}_K(0)=\int_K 1\,dx=V(K),\\
 \nabla F(0)&=\left.\nabla_\zeta\int_K e^{-i\zeta\cdot x}\,dx\right|_{\zeta=0}
 =-i\int_K x\,dx=-iV(K)x_K.
\end{align*}
Similarly, $G(0)=V(L)$ and $\nabla G(0)=-iV(L)x_L$. Since the functions below have finite exponential type, \eqref{eq:normalized-divisor-jet} and uniqueness in Lemma~\ref{lem:hermitian-subdivisor-type} yield
\[
 \frac{e^{ix_K\cdot\zeta}F(\zeta)}{V(K)}=f_D(\zeta)f_E(\zeta),\qquad
 \frac{e^{ix_L\cdot\zeta}G(\zeta)}{V(L)}=f_D(\zeta)f_E(-\zeta).
\]
Write $x_\pm=\tfrac12(x_K\pm x_L)$ and define
\[
 \alpha(\zeta)=e^{-ix_+\cdot\zeta}f_D(\zeta),\qquad \beta(\zeta)=V(K)e^{-ix_-\cdot\zeta}f_E(\zeta),\qquad\text{for }\zeta\in\C^n.
\]
Since $x_+,x_-\in\R^n$, both $\alpha$ and $\beta$ are Hermitian and of finite exponential type. Moreover, $V(K)=g_K(0)=g_L(0)=V(L)$. Thus
\[
 F=\alpha\beta,\qquad G=\alpha\beta^-,\qquad \alpha(0)=f_D(0)=1.
\]

\textbf{(ii)} Define
\begin{align*}
 P_\theta(\zeta)&=\alpha(\zeta+i\theta)\beta(\zeta-i\theta),\\
 Q_\theta(\zeta)&=\alpha(\zeta+i\theta)\beta(-\zeta+i\theta),\qquad\text{for }\zeta\in\C^n,\ \theta\in\R^n.
\end{align*}
By Hermitian symmetry of $\beta$, we have $\beta\bigl(-\xi+i(\eta-\theta)\bigr)=\overline{\beta\bigl(\xi+i(\eta-\theta)\bigr)}$,
and hence
\begin{equation}\label{eq:shifted-moduli}
 |P_\theta(\xi+i\eta)|=|Q_\eta(\xi+i\theta)|,\qquad\text{for }\xi,\eta,\theta\in\R^n.
\end{equation}
For $\xi,\theta\in\R^n$, \eqref{eq:shifted-moduli} and \eqref{eq:factorization} yield
\begin{equation}\label{eq:real-moduli}
\begin{aligned}
 |P_\theta(\xi)|&=|Q_0(\xi+i\theta)|=|\widehat{\ind}_L(\xi+i\theta)|,\\
 |Q_\theta(\xi)|&=|P_0(\xi+i\theta)|=|\widehat{\ind}_K(\xi+i\theta)|.
\end{aligned}
\end{equation}
It follows from \eqref{eq:shifted-plancherel} that $P_\theta|_{\R^n},Q_\theta|_{\R^n}\in L^2(\R^n)$. Their inverse Fourier transforms $p_\theta$ and $q_\theta$ are real by Hermitian symmetry.

By (i), the functions $z\mapsto P_\eta(\xi+z\theta)$ and $z\mapsto Q_\eta(\xi+z\theta)$ have exponential type at most $a|\theta|$ for some constant $a>0$ independent of $\xi,\eta,\theta$. From \eqref{eq:real-moduli} and \eqref{eq:laplace-bound}, it follows that for $t\in\R$,
\[
 |P_\eta(\xi+t\theta)|\leqslant Z_L(\eta),\qquad |Q_\eta(\xi+t\theta)|\leqslant Z_K(\eta).
\]
By the Phragm\'en--Lindel\"of theorem~\cite[Lecture~6, Theorem~3]{Levin}, an entire function $f$ of exponential type at most $\sigma$ with $|f(t)|\leqslant M$ for $t\in\R$ satisfies $|f(x+iy)|\leqslant Me^{\sigma y}$ for $x\in\R$ and $y\geqslant0$.
Applying this estimate to $z\mapsto Q_\eta(\xi+z\theta)$ and $z\mapsto P_\eta(\xi+z\theta)$ at $z=i$ with $\sigma=a|\theta|$ and using \eqref{eq:shifted-moduli}, we obtain
\begin{align*}
 |P_\theta(\xi+i\eta)|&=|Q_\eta(\xi+i\theta)|\leqslant e^{a|\theta|}Z_K(\eta)\leqslant V(K)e^{a|\theta|+h_K(\eta)},\\
 |Q_\theta(\xi+i\eta)|&=|P_\eta(\xi+i\theta)|\leqslant e^{a|\theta|}Z_L(\eta)\leqslant V(L)e^{a|\theta|+h_L(\eta)}.
\end{align*}
By the Paley--Wiener--Schwartz theorem~\cite[Theorem~7.3.1]{Hormander}, if the Fourier transform of $f\in L^2(\R^n)$ extends to an entire function $F$ satisfying $|F(\xi+i\eta)|\leqslant be^{h_K(\eta)}$ for some $b>0$ and all $\xi,\eta\in\R^n$, then $\supp f\subseteq K$. For each fixed $\theta$, the two estimates above therefore imply $\supp p_\theta\subseteq K$ and $\supp q_\theta\subseteq L$.

Since $p_\theta$ and $q_\theta$ have compact support, the identities $\widehat p_\theta=P_\theta$ and $\widehat q_\theta=Q_\theta$ extend from $\R^n$ to $\C^n$ by analyticity. From \eqref{eq:shifted-plancherel} and \eqref{eq:shifted-moduli}, it follows that
\[
 \int_K e^{2\eta\cdot x}p_\theta(x)^2\,dx
 =\frac{1}{(2\pi)^n}\int_{\R^n}|Q_\eta(\xi+i\theta)|^2\,d\xi
 =\int_L e^{2\theta\cdot x}q_\eta(x)^2\,dx.
\]

\textbf{(iii)} Let $u\in\R^n$. By \eqref{eq:families} at $\zeta=0$, \eqref{eq:factorization} at $\zeta=isu$ and \eqref{eq:weighted-squares} with $\eta=0$ and $\theta=su$, it follows that
\[
 \langle p_{su},p_0\rangle=\int_K p_{su}(x)\,dx=\widehat p_{su}(0)=\alpha(isu)\beta(-isu)=\widehat{\ind}_L(isu)=Z_L(su)
\]
and
\[
 \|p_{su}\|_2^2=\int_L e^{2su\cdot x}\,dx=Z_L(2su).
\]
Hence
\[
 \|p_{su}-p_0\|_2^2=Z_L(2su)-2Z_L(su)+Z_L(0)=\int_L(e^{su\cdot x}-1)^2\,dx=O(s^2).
\]

Thus the quotients $\frac{p_{su}-p_0}{s}$ are bounded in $L^2(K)$ as $s\to0$. By \eqref{eq:families}, any weak limit point $w_u$ of these quotients satisfies
\[
 \int_K w_u(x)e^{-i\xi\cdot x}\,dx
 =\lim_{s\to0}\frac{\widehat p_{su}(\xi)-\widehat p_0(\xi)}{s}
 =i\,u\cdot(\beta\nabla \alpha-\alpha\nabla \beta)(\xi),\qquad\text{for }\xi\in\R^n.
\]
By uniqueness of the Fourier transform, all such limits coincide and $u\mapsto w_u$ is linear. Extend $w_u$ by zero outside $K$. Let $e_1,\ldots,e_n$ be the standard orthonormal basis of $\R^n$ and define $X_K=\sum_{j=1}^n w_{e_j}e_j$. By weak compactness and uniqueness of the weak limit point,
\[
 \frac{p_{su}-p_0}{s}\rightharpoonup w_u=\sum_{j=1}^n u_jw_{e_j}=u\cdot X_K
 \quad\text{in }L^2(\R^n),\qquad\text{as }s\to0.
\]
Interchanging $K,L$ and replacing $\beta$ by $\beta^-$ yields the assertion for $q_{su}$.
\end{proof}

For a fixed pair $K,L\in\mathcal K^n$ with $g_K=g_L$, take $\alpha,\beta$, $p_\theta,q_\theta$ and $X_K,X_L$ as in Lemma~\ref{prop:factor}.

Let $T$ be a bounded linear operator on $L^2(\R^n;\R)$ and let $u\in\R^n$. Since the difference quotients in Lemma~\ref{prop:factor} (iii) are bounded, we have $p_{su}\to p_0$ in $L^2(\R^n)$ as $s\to0$. Together with the weak convergence of the difference quotients, this implies
\begin{equation}\label{eq:first-variation-norm}
 \left.\frac{d}{ds}\|Tp_{su}\|_2^2\right|_{s=0}
 =\lim_{s\to0}\Bigl\langle T(p_{su}+p_0),\frac{T(p_{su}-p_0)}{s}\Bigr\rangle
 =2\langle Tp_0,T(u\cdot X_K)\rangle.
\end{equation}

For $\eta\in\R^n$, define
\begin{align*}
	D_K(\eta)&=\frac{1}{Z_K(\eta)}\int_K e^{\eta\cdot x}X_K(x)\,dx,\\
	D_L(\eta)&=\frac{1}{Z_L(\eta)}\int_L e^{\eta\cdot x}X_L(x)\,dx.
\end{align*}

By Hermitian symmetry and \eqref{eq:factorization}, $\alpha(i\eta),\beta(i\eta)\in\R$ and $\alpha(i\eta)\beta(i\eta)=Z_K(\eta)>0$ for $\eta\in\R^n$. Since $\alpha(0)=1$, continuity implies $\alpha(i\eta)>0$ and $\beta(i\eta)>0$. Define
\[
 \zeta_K(\eta)=\log\frac{\alpha(i\eta)}{\beta(i\eta)},\qquad
 \zeta_L(\eta)=\log\frac{\alpha(i\eta)}{\beta(-i\eta)},\qquad\text{for }\eta\in\R^n.
\]
Since $Z_L(\eta)=\alpha(i\eta)\beta(-i\eta)$, we have
\begin{equation}\label{eq:potential-parity}
 \zeta_K(\eta)-\log Z_L(\eta)=\zeta_L(\eta)-\log Z_K(\eta)
 =-\log\!\bigl(\beta(i\eta)\beta(-i\eta)\bigr).
\end{equation}

\begin{lemma}\label{lem:fields}
If $K,L\in\mathcal K^n$ satisfy $g_K=g_L$, then for $\eta\in\R^n$,
\begin{gather}
 D_K(\eta)=\nabla\zeta_K(\eta)\in\inter L,\label{eq:gradient-fields}\\
 \int_K e^{\eta\cdot x}|X_K(x)|^2\,dx
 \leqslant 2Z_K(\eta)\max_{x\in L}|x|^2.\label{eq:energy}
\end{gather}
\end{lemma}
\begin{proof}
Let $\eta\in\R^n$. For $\theta\in\R^n$, taking $\zeta=i\eta$ in \eqref{eq:families} yields
\begin{equation}\label{eq:tilted-family}
 \varphi(\theta):=\int_K e^{\eta\cdot x}p_\theta(x)\,dx
 =\widehat p_\theta(i\eta)=\alpha(i(\eta+\theta))\beta(i(\eta-\theta))>0.
\end{equation}
Since $p_0=\ind_K$, we have $\varphi(0)=Z_K(\eta)$. Differentiating \eqref{eq:tilted-family} at $\theta=0$ and using Lemma~\ref{prop:factor} (iii) gives
\[
 \nabla\zeta_K(\eta)=\frac{\nabla\varphi(0)}{\varphi(0)}
 =\frac{1}{Z_K(\eta)}\int_K e^{\eta\cdot x}X_K(x)\,dx=D_K(\eta).
\]

Writing $q=q_{\frac{\eta}{2}}$ and replacing $\eta$ by $\frac{\eta}{2}$ in \eqref{eq:weighted-squares}, we have
\begin{equation}\label{eq:tilted-square}
 \int_K e^{\eta\cdot x}p_\theta(x)^2\,dx=\int_L e^{2\theta\cdot x}q(x)^2\,dx.
\end{equation}
At $\theta=0$, this reduces to $\int_L q(x)^2\,dx=Z_K(\eta)$.

Let $u\in\mathbb S^{n-1}$. By \eqref{eq:tilted-family} and \eqref{eq:tilted-square}, we have for $s\in\R$,
\[
 H(s):=\int_K e^{\eta\cdot x}(p_{su}(x)-1)^2\,dx
 =\int_L e^{2s\,u\cdot x}q(x)^2\,dx-2\varphi(su)+\varphi(0).
\]
Since $L$ is bounded and $\varphi$ is smooth by \eqref{eq:tilted-family}, $H$ is smooth. From $H(s)\geqslant H(0)=0$ and $\nabla\varphi(0)=Z_K(\eta)D_K(\eta)$, it follows that
\[
 0=\frac12H'(0)=\int_L(u\cdot x)q(x)^2\,dx-Z_K(\eta)\,u\cdot D_K(\eta).
\]
Since $u\cdot x<h_L(u)$ for almost every $x\in L$ and $\int_L q(x)^2\,dx=Z_K(\eta)>0$, we have
\[
 h_L(u)-u\cdot D_K(\eta)
 =\frac{1}{Z_K(\eta)}\int_L\bigl(h_L(u)-u\cdot x\bigr)q(x)^2\,dx>0.
\]
Hence $D_K(\eta)\in\inter L$.

It remains to prove \eqref{eq:energy}. The arithmetic--geometric mean inequality, \eqref{eq:tilted-family}, \eqref{eq:factorization} and the Cauchy--Schwarz inequality yield
\[
 \frac{\varphi(su)+\varphi(-su)}{2}\geqslant\sqrt{\varphi(su)\varphi(-su)}
 =\sqrt{Z_K(\eta+su)Z_K(\eta-su)}\geqslant Z_K(\eta)=\varphi(0).
\]
Thus $\left.\frac{d^2}{ds^2}\varphi(su)\right|_{s=0}\geqslant0$. Since $H(0)=H'(0)=0$, Lemma~\ref{prop:factor} (iii) and weak lower semicontinuity of the norm in $L^2(K,e^{\eta\cdot x}\,dx)$ imply
\[
 \int_K e^{\eta\cdot x}(u\cdot X_K(x))^2\,dx
 \leqslant\lim_{s\to0}\frac{H(s)}{s^2}
 =\frac12H''(0)
 \leqslant2\int_L(u\cdot x)^2q(x)^2\,dx.
\]
Summing over an orthonormal basis and using $\int_L q(x)^2\,dx=Z_K(\eta)$ yields \eqref{eq:energy}.
\end{proof}

\vskip 25pt
\section{\bf The odd parts of surface area measures}\label{sec:odd-part}
\vskip 5pt
Throughout this section, suppose that $K,L\in\mathcal K^3$ satisfy $g_K=g_L$. By Lemma~\ref{lem:invariants}, $S_K^{\mathrm e}=S_L^{\mathrm e}$. For the odd parts, we prove that $S_L^{\mathrm o}=\tau S_K^{\mathrm o}$, where $\tau$ is an even Lipschitz function on $\mathbb S^2$ with $\tau(u)\in\{-1,1\}$ for $u\in\supp|S_K^{\mathrm o}|$.

\subsection{Weak limits of vector fields in boundary layers}\label{sec:collars}
Let $M\in\{K,L\}$. Write $\delta_M(x)=\dist(x,\partial M)$ for $x\in M$ and $d_u(x)=h_M(u)-u\cdot x$ for $x\in\R^3$ and $u\in\mathbb S^2$. Then, for $x\in M$,
\begin{align*}
 \delta_M(x)
 &=\max\{s\geqslant0:x+sB^3\subseteq M\}\\
 &=\max\{s\geqslant0:u\cdot x+s\leqslant h_M(u)\text{ for all }u\in\mathbb S^2\}\\
 &=\min_{u\in\mathbb S^2}\bigl(h_M(u)-u\cdot x\bigr)=\min_{u\in\mathbb S^2}d_u(x).
\end{align*}
Write $C(u,t)=\{x\in M:d_u(x)\leqslant t\}$ for the cap of depth $t>0$ in direction $u$. Thus the inner boundary layer of width $t$ is
\[
 \{x\in M:\delta_M(x)\leqslant t\}=\bigcup_{u\in\mathbb S^2}C(u,t).
\]

For $0<a\leqslant1$, we have $C(u,at)\subseteq C(u,t)$. Suppose $a>1$ and let $p\in F_M(u)$. For $x\in C(u,at)$, the convexity of $M$ and the identity $d_u(p)=0$ imply
\[
 p+\frac{x-p}{a}\in M,\qquad d_u\!\Bigl(p+\frac{x-p}{a}\Bigr)=\frac{d_u(x)}{a}\leqslant t.
\]
Hence $C(u,at)\subseteq p+a\bigl(C(u,t)-p\bigr)$. Thus
\begin{equation}\label{eq:cap-dilation}
 V\bigl(C(u,at)\bigr)\leqslant\max\{1,a^3\}V\bigl(C(u,t)\bigr),\qquad\text{for }a,t>0.
\end{equation}

Since $\delta_M$ is $1$-Lipschitz, it is differentiable almost everywhere in $\inter M$. At such a point $x$, let $p\in\partial M$ satisfy $|x-p|=\delta_M(x)$. Since $\delta_M(y)\leqslant|y-p|$ with equality at $y=x$, it follows that
\[
 \nabla\delta_M(x)=\frac{x-p}{\delta_M(x)},\qquad |\nabla\delta_M(x)|=1.
\]
Thus $p=x-\delta_M(x)\nabla\delta_M(x)$ is the unique point of $\partial M$ nearest to $x$. Denote it by $\pi_M(x)$.

For $s\geqslant0$, define the inner parallel set $M_s$ by
\[
 M_s=\{x\in\R^3:x+sB^3\subseteq M\}.
\]
Then
\[
 M_s=\{x\in M:\delta_M(x)\geqslant s\},\qquad
 \partial M_s=\{x\in M:\delta_M(x)=s\}.
\]
As $s\to0^+$, $M_s\to M$ and hence $\HH^2(\partial M_s)\to\HH^2(\partial M)$. Since $|\nabla\delta_M|=1$ almost everywhere in $\inter M$, the coarea formula~\cite[Theorem~3.10]{EvansGariepy} yields
\begin{equation}\label{eq:inner-collar-mass}
 V\bigl(\{x\in M:\delta_M(x)\leqslant t\}\bigr)=\int_0^t\HH^2(\partial M_s)\,ds
 =t\HH^2(\partial M)+o(t),\qquad\text{as }t\to0^+.
\end{equation}

\begin{lemma}\label{lem:cap-cover}
There exists a constant $c_M>0$ depending only on $M$ such that, for sufficiently small $t>0$, every family $\mathcal C$ of depth-$t$ caps of $M$ contains caps $C_i=C(u_i,t)$, $i=1,\ldots,m$, satisfying
\begin{equation}\label{eq:cap-budget}
 \bigcup_{C\in\mathcal C}C\subseteq\bigcup_{i=1}^m C(u_i,8t),\qquad
 \sum_{i=1}^m V(C_i)\leqslant c_M t.
\end{equation}
\end{lemma}
\begin{proof}
Fix $0<t<\diam M$. For each $C\in\mathcal C$, let $z$ be its centroid. By convexity, for $x\in C$, $v\in\mathbb S^2$ and $0\leqslant s\leqslant1$,
\[
 sx+(1-s)C\subseteq C\cap\{d_v\geqslant s d_v(x)\}.
\]
Hence
\begin{align*}
 V(C)d_v(z)
 &=\int_0^\infty V(C\cap\{d_v\geqslant r\})\,dr\\
 &\geqslant d_v(x)V(C)\int_0^1(1-s)^3\,ds
 =\frac14 d_v(x)V(C).
\end{align*}
Write $H=\frac12(z+C)$. Then $V(H)=\frac18V(C)$ and, since $2y-z\in C$ for $y\in H$,
\[
 d_v(x)\leqslant4d_v(z)=8d_v(y)-4d_v(2y-z)\leqslant8d_v(y).
\]
Thus $H\cap C(v,t)\ne\varnothing$ implies $C\subseteq C(v,8t)$.

Consider any finite family $H_1,\ldots,H_j$ with pairwise disjoint interiors and corresponding caps $C_i=C(u_i,t)$. Since $C(u_i,\diam M)=M$ and $H_i\subseteq C_i\subseteq\{\delta_M\leqslant t\}$, \eqref{eq:cap-dilation} and \eqref{eq:inner-collar-mass} imply, for sufficiently small $t>0$,
\begin{align*}
 j\Bigl(\frac{t}{\diam M}\Bigr)^3 V(M)
 &\leqslant\sum_{i=1}^j V(C_i)=8V\Bigl(\bigcup_{i=1}^j H_i\Bigr)\\
 &\leqslant8V\bigl(\{x\in M:\delta_M(x)\leqslant t\}\bigr)\leqslant c_M t.
\end{align*}

Thus $j$ is bounded for fixed $t$. Let $H_1,\ldots,H_m$ be such a family of largest cardinality. For each $C\in\mathcal C$, its associated set $H$ meets some $H_i\subseteq C(u_i,t)$ by maximality. Hence $C\subseteq C(u_i,8t)$, which yields \eqref{eq:cap-budget}.
\end{proof}

Recall that $X_M\in L^2(\R^3;\R^3)$ is the vector field from Lemma~\ref{prop:factor} (iii) supported in $M$. Write $R_0=\max_{x\in K\cup L}|x|$.

\begin{lemma}\label{lem:cap-layer-energy}
There exists an absolute constant $c>0$ such that, for $u\in\mathbb S^2$ and $t>0$,
\begin{equation}\label{eq:cap-energy}
 \int_{C(u,t)}|X_M(x)|^2\,dx\leqslant cR_0^2V\bigl(C(u,t)\bigr).
\end{equation}
Consequently,
\begin{equation}\label{eq:layer-energy}
 \int_{\{x\in M:\delta_M(x)\leqslant t\}}|X_M(x)|^2\,dx=O(t),\qquad\text{as }t\to0^+.
\end{equation}
\end{lemma}
\begin{proof}
From $e^{-\frac{d_u(x)}{t}+1}\geqslant 1$ on $C(u,t)$, \eqref{eq:energy} with $\eta=\frac ut$, Fubini's theorem and \eqref{eq:cap-dilation}, it follows that
\begin{align*}
 \int_{C(u,t)}|X_M(x)|^2\,dx
 &\leqslant e\int_M e^{-\frac{d_u(x)}{t}}|X_M(x)|^2\,dx\\
 &\leqslant 2eR_0^2\int_M e^{-\frac{d_u(x)}{t}}\,dx\\
 &=2eR_0^2\int_0^\infty e^{-s}V\bigl(C(u,st)\bigr)\,ds\\
 &\leqslant cR_0^2 V\bigl(C(u,t)\bigr).
\end{align*}

Take $\mathcal C=\{C(u,t):u\in\mathbb S^2\}$ in \eqref{eq:cap-budget}. From $\bigcup_{C\in\mathcal C}C=\{x\in M:\delta_M(x)\leqslant t\}$, \eqref{eq:cap-energy} and \eqref{eq:cap-dilation} with $a=8$, it follows that
\begin{align*}
 \int_{\{x\in M:\delta_M(x)\leqslant t\}}|X_M(x)|^2\,dx
 &\leqslant\sum_i\int_{C(u_i,8t)}|X_M(x)|^2\,dx\\
 &\leqslant cR_0^2\sum_i V(C(u_i,8t))
 =O\!\biggl(\sum_i V(C_i)\biggr)=O(t).
\end{align*}
This proves \eqref{eq:layer-energy}.
\end{proof}

For $h>0$, define $\Psi_{M,h}(x)=\bigl(\pi_M(x),\frac{\delta_M(x)}{h}\bigr)$ for almost every $x\in M$. The pushforward of a Borel measure $\mu$ on $X$ under a measurable map $T:X\to Y$ is the measure $T_\#\mu$ on $Y$ defined by $(T_\#\mu)(E)=\mu(T^{-1}(E))$ for each Borel set $E\subseteq Y$. For $r>0$, write $\Sigma_r=\partial M\cap(M_r+rB^3)$.

\begin{lemma}\label{lem:collar}
For each $h>0$, there exists a measurable function $\vartheta_{M,h}\colon\partial M\times(0,\infty)\to[0,1]$ such that
\begin{equation}\label{eq:collar-pushforward}
 \frac{1}{h}(\Psi_{M,h})_\#(\ind_M\,dx)=\vartheta_{M,h}(p,s)\,d\HH^2(p)\,ds.
\end{equation}
Moreover, for each $R>0$,
\begin{equation}\label{eq:collar-density}
 \vartheta_{M,h}\to1\quad\text{in }L^1(\partial M\times(0,R))\quad\text{as }h\to0^+.
\end{equation}
As $r\to0^+$, $\HH^2(\partial M\setminus\Sigma_r)\to0$.
\end{lemma}
\begin{proof}
For $t>0$ and $x\in\partial M_t$, let $p\in\partial M$ satisfy $|x-p|=\delta_M(x)=t$. Then $x+tB^3\subseteq M$ and $p\in\Sigma_t$. Since
\[
 |x-p|=t\leqslant\delta_M(y)\leqslant|y-p|,\qquad\text{for }y\in M_t,
\]
$x$ is the metric projection of $p$ onto $M_t$.

For a Borel set $E\subseteq\partial M\times(0,\infty)$, write $E_s=\{p\in\partial M:(p,s)\in E\}$. For almost every $s>0$ with $M_{hs}\ne\varnothing$, the $1$-Lipschitz metric projection onto $M_{hs}$ maps $E_s$ onto a set containing $\{x\in\partial M_{hs}:\pi_M(x)\in E_s\}$. The coarea formula~\cite[Theorem~3.10]{EvansGariepy} with $t=hs$ then yields
\[
 \frac{1}{h}V\bigl(\Psi_{M,h}^{-1}(E)\bigr)=\int_0^\infty\HH^2\bigl(\{x\in\partial M_{hs}:\pi_M(x)\in E_s\}\bigr)\,ds\leqslant\int_0^\infty\HH^2(E_s)\,ds.
\]
The first assertion follows from this estimate and the Radon--Nikodym theorem~\cite[Theorem~1.30]{EvansGariepy}.

Let $R>0$. From $\vartheta_{M,h}\leqslant1$, \eqref{eq:collar-pushforward} and \eqref{eq:inner-collar-mass}, it follows that
\begin{align*}
 \|\vartheta_{M,h}-1\|_{L^1(\partial M\times(0,R))}
 &=\int_{\partial M}\int_0^R\bigl(1-\vartheta_{M,h}(p,s)\bigr)\,ds\,d\HH^2(p)\\
 &=R\HH^2(\partial M)-\frac{1}{h}\int_0^{hR}\HH^2(\partial M_t)\,dt\to0
 \qquad\text{as }h\to0^+.
\end{align*}

For $p\in\Sigma_r$, every supporting plane of $M$ at $p$ is tangent to the inscribed ball of radius $r$ at $p$. Thus $\nu_M(p)$ is unique and the ball has center $p-r\nu_M(p)$. For sufficiently small $r>0$, the image of $\Sigma_r$ under the metric projection onto $M_r$ contains $\partial M_r$. Since this projection is $1$-Lipschitz, it follows that
\[
 0\leqslant\HH^2(\partial M\setminus\Sigma_r)
 \leqslant\HH^2(\partial M)-\HH^2(\partial M_r)\to0,\qquad\text{as }r\to0^+.
\]
This completes the proof.
\end{proof}

For $h>0$ and almost every $x\in M$, write $(p,s)=\Psi_{M,h}(x)$. Since the ball $x+hsB^3$ touches $\partial M$ at $p$, we have
\[
 x=p-hs\nu_M(p).
\]
Taking a Borel representative of $X_M$, define
\[
 w_{M,h}(p,s)=\vartheta_{M,h}(p,s)X_M\bigl(p-hs\nu_M(p)\bigr),
 \qquad\text{for }(p,s)\in\partial'M\times(0,\infty).
\]
Since $0\leqslant\vartheta_{M,h}\leqslant1$, it follows from \eqref{eq:collar-pushforward}, \eqref{eq:layer-energy} and $X_M\in L^2(M)$ that, for $R>0$,
\begin{equation}\label{eq:collar-energy}
 \begin{aligned}
 &\int_{\partial M}\int_0^R|w_{M,h}(p,s)|^2\,ds\,d\HH^2(p)\\
 &\leqslant\int_{\partial M}\int_0^R\bigl|X_M(p-hs\nu_M(p))\bigr|^2\vartheta_{M,h}(p,s)\,ds\,d\HH^2(p)\\
 &=\frac1h\int_{\{x\in M:\delta_M(x)\leqslant hR\}}|X_M(x)|^2\,dx\leqslant cR.
 \end{aligned}
\end{equation}

\begin{lemma}\label{lem:ridge-injectivity}
Suppose that $\lambda$ is a locally finite signed Radon measure on $\mathbb S^2\times(0,\infty)$ invariant under $(u,s)\mapsto(-u,s)$ and that $|\lambda|(\mathbb S^2\times(0,R))\leqslant cR$ for $R>0$. If
\[
 \lambda\bigl(\{(u,s):s<|u\cdot v|\}\bigr)=0,\qquad\text{for }v\in\R^3,
\]
then $\lambda=0$.
\end{lemma}
\begin{proof}
Let $\mu=T_\#\lambda$, where $T(u,s)=\frac{u}{s}$ is a homeomorphism from $\mathbb S^2\times(0,\infty)$ onto $E=\R^3\setminus\{0\}$. Then $\mu$ is even and $|\mu|=T_\#|\lambda|$. Since $\min\{1,|x|^2\}=\int_0^1 2r\,\ind_{\{|x|>r\}}\,dr$, Fubini's theorem and the hypothesis yield
\begin{align*}
 \int_E\min\{1,|x|^2\}\,d|\mu|(x)
 &=\int_0^1 2r\,|\mu|(\{x:|x|>r\})\,dr\\
 &=\int_0^1 2r\,|\lambda|\Bigl(\mathbb S^2\times\bigl(0,\tfrac{1}{r}\bigr)\Bigr)\,dr\leqslant2c.
\end{align*}

For $\xi\in\R^3$, write $q(x)=|\xi\cdot x|$. If $\xi\ne0$, taking $R=\frac{|\xi|}{a}$ and $v=\frac{\xi}{a}$ in the hypotheses yields, for $a>0$,
\begin{align*}
 |\mu|(\{q>a\})&\leqslant|\lambda|\Bigl(\mathbb S^2\times\bigl(0,\tfrac{|\xi|}{a}\bigr)\Bigr)\leqslant\frac{c|\xi|}{a},\\
 \mu(\{q>a\})&=\lambda\bigl(\{(u,s):as<|u\cdot\xi|\}\bigr)=0.
\end{align*}
Both relations hold trivially for $\xi=0$. Thus $\mu(\{a<q\leqslant b\})=0$ for $0<a<b$, and hence $q_\#(\mu|_{\{q>\varepsilon\}})=0$ for $\varepsilon>0$. Since $1-\cos q(x)\leqslant(2+|\xi|^2)\min\{1,|x|^2\}$, we have $1-\cos q\in L^1(|\mu|)$. By the dominated convergence theorem,
\begin{equation}\label{eq:ridge-cosine}
 I(\xi):=\int_E\bigl(\cos(\xi\cdot x)-1\bigr)\,d\mu(x)
 =\lim_{\varepsilon\to0^+}\int_{\{q>\varepsilon\}}(\cos q-1)\,d\mu=0.
\end{equation}

For $a\in\R^3$, the measure $d\mu_a(x)=(1-\cos(a\cdot x))\,d\mu(x)$ is finite and even. By \eqref{eq:ridge-cosine},
\[
 \widehat{\mu_a}(\xi)=I(\xi)-\frac{I(\xi+a)+I(\xi-a)}{2}=0.
\]
Hence $\mu_a=0$ by uniqueness of the Fourier transform. Since
\[
 E=\bigcup_{a\in\mathbb Q^3}\{x\in E:\cos(a\cdot x)\ne1\},
\]
we have $\mu=0$ and thus $\lambda=0$.
\end{proof}

\begin{lemma}\label{prop:collar-even}
For $(M,N)\in\{(K,L),(L,K)\}$, suppose that along a sequence $h_j\to0^+$,
\[
 w_{M,h_j}\rightharpoonup w_M\quad\text{in }L^2(\partial M\times(0,R);\R^3),\qquad\text{for each }R>0.
\]
Then for every even $F\in C(\mathbb S^2;\R^3)$ and almost every $s>0$,
\begin{equation}\label{eq:collar-even}
 \int_{\partial M}F(\nu_M(p))\cdot w_M(p,s)\,d\HH^2(p)
 =\int_{\partial N}F(\nu_N(p))\cdot p\,d\HH^2(p).
\end{equation}
\end{lemma}
\begin{proof}
\textbf{Step 1.} For $a\in\R^3$, prove that
\begin{equation}\label{eq:loss}
 \sum_{\sigma=\pm1}\int_{M\setminus(M+\sigma a)}X_M(x)\,dx
 =\sum_{\sigma=\pm1}\int_{N\setminus(N+\sigma a)}x\,dx.
\end{equation}

Write $T_a f=f-f(\cdot-a)$. For $s\in\R$ and $u\in\R^3$, \eqref{eq:real-moduli} and Plancherel's identity give
\[
 \|T_a p_{su}\|_2^2=\|T_a(e^{su\cdot x}\ind_L)\|_2^2,\qquad
 \|T_a q_{su}\|_2^2=\|T_a(e^{su\cdot x}\ind_K)\|_2^2.
\]
By \eqref{eq:first-variation-norm} and its analogue for $q_{su}$, differentiation at $s=0$ yields
\[
 \langle T_a\ind_M,T_a(u\cdot X_M)\rangle
 =\langle T_a\ind_N,T_a\bigl((u\cdot x)\ind_N\bigr)\rangle.
\]
For $f\in L^2(\R^3;\R)$ supported in $M$, a change of variables yields
\[
 \langle T_a\ind_M,T_a f\rangle
 =\int_M (2-\ind_{M+a}-\ind_{M-a})f\,dx
 =\sum_{\sigma=\pm1}\int_{M\setminus(M+\sigma a)}f(x)\,dx.
\]
Since $u$ is arbitrary, \eqref{eq:loss} follows.

\vskip 3pt
\textbf{Step 2.} For $v\in\R^3$, prove that
\begin{equation}\label{eq:ridge}
 \int_{\partial M}\int_0^{|v\cdot\nu_M(p)|}w_M(p,s)\,ds\,d\HH^2(p)
 =\int_{\partial N}p\,|v\cdot\nu_N(p)|\,d\HH^2(p).
\end{equation}

Fix $v\in\R^3\setminus\{0\}$ and take $a=hv$ in \eqref{eq:loss}, with $h>0$. Then
\[
 M\setminus(M+\sigma hv)\subseteq\{x\in M:\delta_M(x)<h|v|\},\qquad\text{for }\sigma=\pm1.
\]
For $p\in\partial'M$, write
\[
 b_{M,h}(p,s)=\sum_{\sigma=\pm1}\ind_{M\setminus(M+\sigma hv)}
   \bigl(p-hs\nu_M(p)\bigr),\qquad\text{for }0<s<|v|.
\]
Let $r>0$ and $p\in\Sigma_r$, and write $u=\nu_M(p)$. Since $p-ru+rB^3\subseteq M\subseteq\{y:(y-p)\cdot u\leqslant0\}$ and $|ru+hz|^2-r^2=2rh\,u\cdot z+h^2|z|^2$, it follows that
\[
 \lim_{h\to0^+}\ind_M(p+hz)=\ind_{\{u\cdot z<0\}},\qquad\text{for }u\cdot z\ne0.
\]
Taking $z=-su$ and $z=-su-\sigma v$, we have
\[
 b_{M,h}(p,s)\to\sum_{\sigma=\pm1}\ind_{\{s+\sigma\,u\cdot v<0\}}
 =\ind_{\{s<|u\cdot v|\}},\qquad\text{for }s\ne|u\cdot v|.
\]
By Lemma~\ref{lem:collar}, $\bigcup_{j\geqslant1}\Sigma_{\frac1j}$ has full $\HH^2$-measure in $\partial M$. Since $0\leqslant b_{M,h}\leqslant2$, the dominated convergence theorem yields
\[
 b_{M,h}\to\ind_{\{s<|\nu_M(p)\cdot v|\}}\quad\text{in }L^2(\partial M\times(0,|v|))\quad\text{as }h\to0^+.
\]

Dividing \eqref{eq:loss} by $h$ and using \eqref{eq:collar-pushforward} and the definition of $w_{M,h}$, we obtain
\begin{align*}
 &\int_{\partial M}\int_0^{|v|}b_{M,h}(p,s)w_{M,h}(p,s)\,ds\,d\HH^2(p)\\
 ={}&\int_{\partial N}\int_0^{|v|}b_{N,h}(p,s)
   \bigl(p-hs\nu_N(p)\bigr)\vartheta_{N,h}(p,s)\,ds\,d\HH^2(p).
\end{align*}
By \eqref{eq:collar-density} and $0\leqslant\vartheta_{N,h}\leqslant1$,
\[
 \bigl(p-hs\nu_N(p)\bigr)\vartheta_{N,h}(p,s)\to p\quad\text{in }L^2(\partial N\times(0,|v|);\R^3)\quad\text{as }h\to0^+.
\]
Along the given sequence, the weak convergence of $w_{M,h_j}$ and the strong convergence of $b_{M,h_j}$ and $b_{N,h_j}$ now imply \eqref{eq:ridge}.

\vskip 3pt
\textbf{Step 3.} Prove \eqref{eq:collar-even}.

Define the locally finite vector-valued Radon measure $\gamma$ on $\mathbb S^2\times(0,\infty)$ by
\[
 \gamma=(\nu_M\times\mathrm{id})_\#\bigl(w_M(p,s)\,d\HH^2(p)\,ds\bigr)
       -(\nu_N\times\mathrm{id})_\#\bigl(p\,d\HH^2(p)\,ds\bigr).
\]
Then \eqref{eq:ridge} reads
\[
 \gamma\bigl(\{(u,s):s<|u\cdot v|\}\bigr)=0,\qquad\text{for }v\in\R^3.
\]
Since $|(-u)\cdot v|=|u\cdot v|$, this identity also holds for $\gamma^{\mathrm e}$, the even part of $\gamma$ in $u$.
For $R>0$, weak lower semicontinuity in \eqref{eq:collar-energy} and the Cauchy--Schwarz inequality imply
\[
 |\gamma^{\mathrm e}|(\mathbb S^2\times(0,R))
 \leqslant\sqrt{R\HH^2(\partial M)}\|w_M\|_{L^2(\partial M\times(0,R))}
       +R\int_{\partial N}|p|\,d\HH^2(p)\leqslant cR.
\]
Lemma~\ref{lem:ridge-injectivity} applied to each component now implies $\gamma^{\mathrm e}=0$. For every even $F\in C(\mathbb S^2;\R^3)$ and $\eta\in C_c((0,\infty))$, it follows that
\[
 \int_{\mathbb S^2\times(0,\infty)}\eta(s)F(u)\cdot d\gamma(u,s)
 =\int_{\mathbb S^2\times(0,\infty)}\eta(s)F(u)\cdot d\gamma^{\mathrm e}(u,s)=0.
\]
Since $\eta$ is arbitrary, \eqref{eq:collar-even} holds for almost every $s>0$.
\end{proof}

\subsection{Comparison of the odd parts}\label{sec:localization}
Fix a nonnegative $\chi\in C_c^\infty((0,\infty))$ with $\int_0^\infty\chi(\rho)\,d\rho=1$. For $h>0$, define
\begin{equation}\label{eq:radial-average}
 \mathcal{A}_{M,h}(u)=\int_0^\infty\chi(\rho)\,u\cdot D_M\!\left(\frac{\rho u}{h}\right)\,d\rho,\qquad
 \text{for }u\in\mathbb S^2.
\end{equation}

Recall that $D_M(\eta)=\dfrac{1}{Z_M(\eta)}\int_M e^{\eta\cdot x}X_M(x)\,dx$ for $\eta\in\R^3$. By \eqref{eq:gradient-fields} and symmetry, $D_M=\nabla\zeta_M$ and $|D_M|\leqslant R_0$, so $|\mathcal{A}_{M,h}|\leqslant R_0$. Integrating by parts in $\rho$, we obtain
\begin{equation}\label{eq:radial-by-parts}
 \mathcal{A}_{M,h}(u)=-h\int_0^\infty\chi'(\rho)\zeta_M\!\left(\frac{\rho u}{h}\right)\,d\rho.
\end{equation}
For $u,v\in\mathbb S^2$, \eqref{eq:radial-by-parts} and $\operatorname{Lip}\zeta_M=\sup_{\eta\in\R^3}|D_M(\eta)|\leqslant R_0$ imply
\begin{align*}
 |\mathcal{A}_{M,h}(u)-\mathcal{A}_{M,h}(v)|
 &\leqslant h\int_0^\infty|\chi'(\rho)|
 \left|\zeta_M\!\left(\frac{\rho u}{h}\right)-\zeta_M\!\left(\frac{\rho v}{h}\right)\right|\,d\rho\\
 &\leqslant R_0|u-v|\int_0^\infty\rho|\chi'(\rho)|\,d\rho.
\end{align*}
Hence
\begin{equation}\label{eq:radial-lipschitz}
 \operatorname{Lip}\mathcal{A}_{M,h}\leqslant R_0\int_0^\infty\rho|\chi'(\rho)|\,d\rho.
\end{equation}

Define
\[
 k(s)=\int_0^\infty\chi(\rho)\rho e^{-\rho s}\,d\rho,\qquad\text{for }s>0.
\]
Write $a_0=\min\supp\chi$ and $a_1=\max\supp\chi$. Then $0<a_0\leqslant a_1$ and
\[
 \int_0^\infty k(s)\,ds=1,\qquad
 a_0e^{-a_1s}\leqslant k(s)\leqslant a_1e^{-a_0s},\qquad\text{for }s>0.
\]

Fix $\psi\in C(\partial M)$. For $h>0$ and a Borel set $A\subseteq\partial M$, define
\[
 I_h(A)=\frac1h\int_{\pi_M^{-1}(A)}
 \psi(\pi_M(x))k\!\left(\frac{\delta_M(x)}h\right)
 \Bigl(\nu_M(\pi_M(x))\cdot X_M(x)-\mathcal A_{M,h}\bigl(\nu_M(\pi_M(x))\bigr)\Bigr)\,dx.
\]
For each $h>0$, let $U_h$ be a nonempty finite subset of $\mathbb S^2$ and write
\[
 A_h(u)=\bigl\{p\in\partial M:d_u(p)=\min_{v\in U_h}d_v(p)\leqslant8h\bigr\},
 \qquad\text{for }u\in U_h.
\]

\begin{lemma}\label{lem:cap-localization}
Suppose that there exists $r>0$ such that $U_h\subseteq\nu_M(\Sigma_r)$ for sufficiently small $h>0$. Then
\[
 \max_{u\in U_h}\frac{h\,|I_h(A_h(u))|}{V(C(u,h))}\to0
 \qquad\text{as }h\to0^+.
\]
\end{lemma}
\begin{proof}
\textbf{Step 1.} Prove that for each sequence $h_j\to0^+$ there exist affine isomorphisms $x_j$, a convex function $\varphi:\R^2\to[0,\infty]$, and a vector field $X_\infty$ such that, along a subsequence,
\[
 x_j^{-1}(M)\to\epi\varphi\quad\text{locally},\qquad
 X_M\circ x_j\rightharpoonup X_\infty\quad\text{in }L^2_{\mathrm{loc}}(\R^3;\R^3).
\]

For simplicity, we omit the subscript $M$. Let $u_j\in U_{h_j}$ attain the maximum for $h=h_j$, and write $A_j=A_{h_j}(u_j)$ and $C_j=C(u_j,h_j)$. For large $j$, we have $h_j<r$ and $U_{h_j}\subseteq\nu(\Sigma_r)$, and hence $u_j=\nu(p_j)$ for some $p_j\in\Sigma_r$.

In orthonormal coordinates on $u_j^\perp$, write $S_j=(C_j-p_j)|u_j^\perp$. The section of the inscribed ball at depth $h_j$ yields
\[
 \sqrt{rh_j}\,B^2\subseteq\sqrt{2rh_j-h_j^2}\,B^2\subseteq S_j.
\]
Let $a,b\in S_j$ maximize $|\det[a,b]|$ and write $J_j=[a,b]$. Then $b_j:=|\det J_j|\geqslant rh_j>0$. By convexity, Cramer's rule and the choice of $a,b$,
\[
 \Delta=\operatorname{conv}\{0,e_1,e_2\}\subseteq J_j^{-1}S_j\subseteq[-1,1]^2\subseteq2B^2.
\]

From $\sqrt{rh_j}\,J_j^{-1}B^2\subseteq2B^2$ and $|a|,|b|\leqslant\diam M$, it follows that
\[
 h_j\|J_j^{-1}\|\leqslant2\sqrt{\frac{h_j}{r}},\qquad
 \|J_j\|\leqslant |a|+|b|\leqslant2\diam M.
\]
Let $x,y\in C_j-p_j$ have orthogonal projections $a,b$ onto $u_j^\perp$, respectively. By convexity and the definition of $S_j$,
\begin{equation}\label{eq:detbudget}
 \frac{h_jb_j}{6}=V\bigl(\operatorname{conv}\{0,-h_ju_j,x,y\}\bigr)\leqslant V(C_j)\leqslant h_j\vol_2(S_j)\leqslant4h_jb_j.
\end{equation}

Regard $J_j$ as an isomorphism from $\R^2$ onto $u_j^\perp\subseteq\R^3$. Since $(p_j,u_j)\in\partial M\times\mathbb S^2$ and $\|J_j\|\leqslant2\diam M$, we may pass to a subsequence along which $(p_j,u_j,J_j)\to(p,u,J_0)$. In the coordinates
\[
 x_j(y,t)=p_j+J_jy-h_jtu_j,\qquad dx=h_jb_j\,dy\,dt,\qquad (y,t)\in\R^2\times\R,
\]
write $\Gamma_j=x_j^{-1}(M)$ and $X_j=X\circ x_j$. For $(y,t)\in\Gamma_j$, we have $h_jt=d_{u_j}(x_j(y,t))\geqslant0$. Convexity and $0\in\Gamma_j$ imply
\[
 \frac{(y,t)}{\max\{1,t\}}\in\Gamma_j\cap\{t\leqslant1\}=x_j^{-1}(C_j),\qquad
 \frac{y}{\max\{1,t\}}\in J_j^{-1}S_j\subseteq2B^2.
\]

Since $0\in\Gamma_j$, we may pass to a further subsequence along which $\Gamma_j\to\Gamma$ locally for some closed convex set $\Gamma$. The preceding bound passes to the limit, so
\[
 \Gamma_j\cup\Gamma\subseteq\bigl\{(y,t):t\geqslant0,\ |y|\leqslant2\max\{1,t\}\bigr\}.
\]
Since $x_j(0,t)=p_j-h_jtu_j$ and $[p_j-ru_j,p_j]\subseteq M$, we have
\[
 \{0\}\times\Bigl[0,\frac{r}{h_j}\Bigr]\subseteq\Gamma_j.
\]
As $\frac{r}{h_j}\to\infty$ and $\Gamma_j\to\Gamma$ locally, it follows that $\{0\}\times[0,\infty)\subseteq\Gamma$.

Let $(y,t)\in\Gamma$ and $s>0$. Since $\bigl(0,\frac{s}{\theta}\bigr)\in\Gamma$ for $0<\theta<1$, convexity gives
\[
 (1-\theta)(y,t)+(0,s)=(1-\theta)(y,t)+\theta\Bigl(0,\frac{s}{\theta}\Bigr)\in\Gamma.
\]
Letting $\theta\to0^+$, we obtain $(y,t+s)\in\Gamma$ by closedness. Thus $\Gamma=\epi\varphi$, where
\[
 \varphi(y)=\inf\{t\geqslant0:(y,t)\in\Gamma\},\qquad\text{for }y\in\R^2,
\]
with $\inf\varnothing=\infty$. Since $\Gamma$ is closed and convex, $\varphi$ is lower semicontinuous and convex. We also have $\varphi(0)=0$ since $0\in\Gamma$.

For $y\in\Delta\subseteq J_j^{-1}S_j$, the segment $\{y\}\times[0,1]$ meets each $\Gamma_j$. Since $\Gamma_j\to\Gamma$ locally, the segment also meets $\Gamma$, so $\varphi(y)\leqslant1$. Thus $\Delta\times[1,\infty)\subseteq\Gamma$ and $\inter\Gamma\ne\varnothing$.

For compact sets $A\subseteq\inter\Gamma$ and $B\subseteq\R^3\setminus\Gamma$, convexity and local convergence imply
\[
 A\subseteq\inter\Gamma_j,\qquad B\cap\Gamma_j=\varnothing,\qquad\text{for sufficiently large }j.
\]
Hence $\ind_{\Gamma_j}\to\ind_\Gamma$ almost everywhere in $\R^3$.

For $t_0\geqslant1$, substituting $x=x_j(y,t)$ and using \eqref{eq:cap-energy}, \eqref{eq:cap-dilation} and \eqref{eq:detbudget}, we have
\begin{equation}\label{eq:rescaled-cap-energy}
 \begin{aligned}
 \int_{\Gamma_j\cap\{t\leqslant t_0\}}(1+|X_j|^2)\,dy\,dt
 &=\frac{1}{h_jb_j}\int_{C(u_j,t_0h_j)}(1+|X|^2)\,dx\\
 &\leqslant(1+cR_0^2)\frac{t_0^3V(C_j)}{h_jb_j}
 \leqslant4(1+cR_0^2)t_0^3.
 \end{aligned}
\end{equation}
By \eqref{eq:rescaled-cap-energy} and a diagonal argument, $X_j\rightharpoonup X_\infty$ in $L^2_{\mathrm{loc}}(\R^3;\R^3)$ along a further subsequence. Since $X_j$ vanishes on each compact subset of $\R^3\setminus\Gamma$ for large $j$, $X_\infty=0$ almost everywhere outside $\Gamma$. Fatou's lemma and weak lower semicontinuity yield
\[
 \int_{\Gamma\cap\{t\leqslant t_0\}}(1+|X_\infty|^2)\,dy\,dt\leqslant4(1+cR_0^2)t_0^3.
\]

\textbf{Step 2.} Prove that $\mathcal A_{h_j}(u_j)\to a_\infty$ for some $a_\infty\in\R$ and that, for almost every $y\in\{\varphi\leqslant8\}$,
\begin{equation}\label{eq:weighted-normal}
 \int_0^\infty k(s)\,u\cdot X_\infty(y,\varphi(y)+s)\,ds=a_\infty.
\end{equation}

For $v\in\R^2$ and $\rho>2|v|$, since $J_j^{-T}v\in u_j^\perp$, we have
\[
 \Bigl(J_j^{-T}v+\frac{\rho}{h_j}u_j\Bigr)\cdot\bigl(x_j(y,t)-p_j\bigr)
 =(J_j^{-T}v)\cdot J_jy-\rho t=v\cdot y-\rho t=:q.
\]
On $(\Gamma_j\cup\Gamma)\cap\{t\geqslant1\}$, we have $|y|\leqslant2t$, so $q\leqslant-(\rho-2|v|)t$. Applying \eqref{eq:rescaled-cap-energy} with $t_0=\ell+1$ and summing over the layers $\ell\leqslant t<\ell+1$, we obtain, for integers $m\geqslant1$,
\begin{equation}\label{eq:rescaled-cap-tail}
 \int_{\Gamma_j\cap\{t\geqslant m\}}e^q(1+|X_j|)\,dy\,dt
 \leqslant c\sum_{\ell=m}^\infty(\ell+1)^3e^{-(\rho-2|v|)\ell}.
\end{equation}
The same estimate holds for $\Gamma,X_\infty$. The right-hand side tends to zero locally uniformly in $(v,\rho)$ as $m\to\infty$.

For $x=x_j(y,t)$ and $\eta=J_j^{-T}v+\frac{\rho}{h_j}u_j$, we have $e^{\eta\cdot x}\,dx=h_jb_j e^{\eta\cdot p_j}e^q\,dy\,dt$.
By Step 1,
\[
 (\Gamma_j\cup\Gamma)\cap\{t\leqslant m\}\subseteq Q_m:=2mB^2\times[0,m],\qquad\text{for }m\geqslant1.
\]
Since $e^q$ is bounded on $Q_m$ and $u_j\to u$, weak $L^2$ convergence and the dominated convergence theorem give, respectively,
\begin{align*}
 \int_{Q_m}e^q\,u_j\cdot X_j\,dy\,dt
 &\to\int_{Q_m}e^q\,u\cdot X_\infty\,dy\,dt,\\
 \int_{Q_m}e^q\,\ind_{\Gamma_j}\,dy\,dt
 &\to\int_{Q_m}e^q\,\ind_\Gamma\,dy\,dt.
\end{align*}
By \eqref{eq:rescaled-cap-tail} we may let $m\to\infty$. Since $\inter\Gamma\ne\varnothing$, we have $\int_\Gamma e^q\,dy\,dt>0$, and hence
\begin{equation}\label{eq:cap-transform-limit}
 \begin{aligned}
 m_j(v,\rho)&:=u_j\cdot D\!\left(J_j^{-T}v+\frac{\rho}{h_j}u_j\right)
 =\frac{\int_{\Gamma_j}e^q\,u_j\cdot X_j\,dy\,dt}{\int_{\Gamma_j}e^q\,dy\,dt}\\
 &\to\frac{\int_\Gamma e^q\,u\cdot X_\infty\,dy\,dt}{\int_\Gamma e^q\,dy\,dt}
 =:m_\infty(v,\rho).
 \end{aligned}
\end{equation}

Taking $v=0$ in \eqref{eq:cap-transform-limit}, we have $m_j(0,\rho)\to m_\infty(0,\rho)$ for $\rho>0$. Since $|\chi(\rho)m_j(0,\rho)|\leqslant R_0\chi(\rho)$, \eqref{eq:radial-average} and the dominated convergence theorem yield
\[
 \mathcal A_{h_j}(u_j)=\int_0^\infty\chi(\rho)m_j(0,\rho)\,d\rho
 \to\int_0^\infty\chi(\rho)m_\infty(0,\rho)\,d\rho=:a_\infty.
\]

Since $D=\nabla\zeta$, it follows from the definition of $m_j$ in \eqref{eq:cap-transform-limit} that
\[
 m_j(v,\rho)=h_j\frac{d}{d\rho}\zeta\!\left(J_j^{-T}v+\frac{\rho}{h_j}u_j\right).
\]
For $2|v|<\rho_1<\rho_2$, integration in $\rho$ and $\operatorname{Lip}\zeta\leqslant R_0$ yield
\begin{align*}
 \left|\int_{\rho_1}^{\rho_2}\bigl(m_j(v,\rho)-m_j(0,\rho)\bigr)\,d\rho\right|
 &=h_j\left|\left[\zeta\!\Bigl(J_j^{-T}v+\frac{\rho}{h_j}u_j\Bigr)
 -\zeta\!\Bigl(\frac{\rho}{h_j}u_j\Bigr)\right]_{\rho_1}^{\rho_2}\right|\\
 &\leqslant2R_0h_j\|J_j^{-1}\|\,|v|
 \leqslant4R_0|v|\sqrt{\frac{h_j}{r}}\to0.
\end{align*}
From $|m_j|\leqslant R_0$, \eqref{eq:cap-transform-limit} and the dominated convergence theorem, it follows that
\[
 \int_{\rho_1}^{\rho_2}\bigl(m_\infty(v,\rho)-m_\infty(0,\rho)\bigr)\,d\rho=0.
\]
By \eqref{eq:rescaled-cap-tail}, the integrand is continuous in $\rho$. Since the interval is arbitrary, we have $m_\infty(v,\rho)=m_\infty(0,\rho)$ for $\rho>2|v|$.

For fixed $\rho>0$, define
\[
 f_\rho(y)=\int_{\varphi(y)}^\infty e^{-\rho t}
 \bigl(u\cdot X_\infty(y,t)-m_\infty(0,\rho)\bigr)\,dt,\qquad
 \text{for almost every }y\in\dom\varphi,
\]
and extend $f_\rho$ by zero outside $\dom\varphi$. For $2|v|<\rho$, the local square integrability of $X_\infty$ and \eqref{eq:rescaled-cap-tail} yield $e^q(1+|X_\infty|)\in L^1(\Gamma)$. From $\Gamma=\epi\varphi$, Fubini's theorem and \eqref{eq:cap-transform-limit}, it follows that
\begin{align}
 \int_{\R^2}e^{v\cdot y}f_\rho(y)\,dy
 &=\int_\Gamma e^q\bigl(u\cdot X_\infty(y,t)-m_\infty(0,\rho)\bigr)\,dy\,dt\label{eq:cap-laplace-zero}\\
 &=\bigl(m_\infty(v,\rho)-m_\infty(0,\rho)\bigr)\int_\Gamma e^q\,dy\,dt=0.\notag
\end{align}

For $\xi\in\R^2$, the function
\[
 z\longmapsto\int_{\R^2}e^{z\xi\cdot y}f_\rho(y)\,dy
\]
is holomorphic for $2|\Re z|\,|\xi|<\rho$ by \eqref{eq:rescaled-cap-tail}. Taking $v=z\xi$ in \eqref{eq:cap-laplace-zero} shows that it vanishes for real $z$ near zero. At $z=-i$, the identity theorem for holomorphic functions gives
\[
 \widehat f_\rho(\xi)=\int_{\R^2}e^{-i\xi\cdot y}f_\rho(y)\,dy=0.
\]
Thus $f_\rho=0$ almost everywhere by uniqueness of the Fourier transform. Substituting $t=\varphi(y)+s$ in the definition of $f_\rho$, we obtain, for almost every $y\in\dom\varphi$,
\[
 \rho\int_0^\infty e^{-\rho s}u\cdot X_\infty(y,\varphi(y)+s)\,ds-m_\infty(0,\rho)
 =\rho e^{\rho\varphi(y)}f_\rho(y)=0.
\]

For $\varphi(y)\leqslant8$ and $t>\varphi(y)$, we have $k(t-\varphi(y))\leqslant a_1e^{8a_0}e^{-a_0t}$. With $t=\varphi(y)+s$, it follows from \eqref{eq:rescaled-cap-tail} at $v=0$ and $\rho=a_0$ that
\[
 \int_{\{\varphi\leqslant8\}}\int_0^\infty k(s)\,\bigl|X_\infty(y,\varphi(y)+s)\bigr|\,ds\,dy
 \leqslant a_1e^{8a_0}\int_\Gamma e^{-a_0t}|X_\infty(y,t)|\,dy\,dt<\infty.
\]
By Fubini's theorem, for almost every $y\in\{\varphi\leqslant8\}$, the identity for $m_\infty(0,\rho)$ holds for $\chi(\rho)\,d\rho$-almost every $\rho$. Integrating in $\rho$ yields \eqref{eq:weighted-normal}.

\vskip 3pt
\textbf{Step 3.} Write $x=x_j(y,t)$. We prove that for almost every $(y,t)\in\inter\Gamma$,
\[
 \frac{\delta(x)}{h_j}\to t-\varphi(y),\qquad
 \nu(\pi(x))\to u,\qquad
 \pi(x)\to p+J_0y.
\]
We also prove that there exists a compact convex set $E\subseteq\{\varphi\leqslant8\}$ such that, along a further subsequence,
\[
 \ind_{A_j}(\pi(x))\to\ind_E(y)\qquad\text{for almost every }(y,t)\in\inter\Gamma.
\]

For each nonempty fiber over $y$, write $\varphi_j(y)=\min\{t:(y,t)\in\Gamma_j\}$. If $y_j\to y\in\inter\dom\varphi$, then by Step 1, for $\varepsilon>0$ and sufficiently large $j$,
\[
 (y_j,\varphi(y)-\varepsilon)\notin\Gamma_j,\qquad
 (y_j,\varphi(y)+\varepsilon)\in\inter\Gamma_j.
\]
By convexity, $\varphi(y)-\varepsilon<\varphi_j(y_j)\leqslant\varphi(y)+\varepsilon$, and hence $\varphi_j(y_j)\to\varphi(y)$.

Since each $x_j$ is an affine isomorphism and $\pi$ is defined almost everywhere in $M$, Step 1 implies that for almost every $(y,t)\in\inter\Gamma$, $\pi(x)$ is defined for sufficiently large $j$. Write $(y'_j,t'_j)=x_j^{-1}(\pi(x))\in\partial\Gamma_j$. Since $J_j(y'_j-y)\in u_j^\perp$ and $\delta(x)\leqslant d_{u_j}(x)=h_jt$,
\[
 |J_j(y'_j-y)|^2+h_j^2(t'_j-t)^2
 =|\pi(x)-x|^2=\delta(x)^2\leqslant h_j^2t^2.
\]
Thus $t'_j\leqslant2t$ and, by Step 1,
\[
 |y'_j-y|\leqslant h_j\|J_j^{-1}\|\,t
 \leqslant2t\sqrt{\frac{h_j}{r}}\to0.
\]

As $y'_j\to y$ and $(y,2t+1)\in\inter\Gamma$, Step 1 gives $(y'_j,2t+1)\in\inter\Gamma_j$ for sufficiently large $j$. Since $t'_j<2t+1$, convexity implies $t'_j=\varphi_j(y'_j)$, and hence
\[
 \pi(x)=x_j\bigl(y'_j,\varphi_j(y'_j)\bigr).
\]

From $\pi(x)-x=\delta(x)\nu(\pi(x))$ and $x_j(y,\varphi_j(y))\in\partial M$, it follows that
\begin{align*}
 t-\varphi_j(y'_j)
 &=\frac{(\pi(x)-x)\cdot u_j}{h_j}
 =\frac{\delta(x)}{h_j}\,\nu(\pi(x))\cdot u_j\\
 &\leqslant\frac{\delta(x)}{h_j}
 \leqslant\frac{\lvert x-x_j(y,\varphi_j(y))\rvert}{h_j}
 =t-\varphi_j(y).
\end{align*}
Since $\varphi_j(y'_j)\to\varphi(y)$ and $\varphi_j(y)\to\varphi(y)$, both bounds tend to $t-\varphi(y)>0$. Thus
\[
 \frac{\delta(x)}{h_j}\to t-\varphi(y),\qquad
 |\nu(\pi(x))-u_j|^2=2\bigl(1-\nu(\pi(x))\cdot u_j\bigr)\to0.
\]
Observe that $\nu(\pi(x))\to u$ as $u_j\to u$. By \eqref{eq:radial-lipschitz} and Step 2, we have
\[
 |\mathcal A_{h_j}\bigl(\nu(\pi(x))\bigr)-a_\infty|
 \leqslant\operatorname{Lip}(\mathcal A_{h_j})|\nu(\pi(x))-u_j|+
 |\mathcal A_{h_j}(u_j)-a_\infty|\to0.
\]
Moreover,
\[
 |\pi(x)-(p+J_0y)|\leqslant h_jt+|x-(p+J_0y)|\to0.
\]

To determine the limit of $\ind_{A_j}(\pi(x))$, write
\[
 E_j=\{y\in\dom\varphi_j:x_j(y,\varphi_j(y))\in A_j\}.
\]
Since $\pi(x)=x_j(y'_j,\varphi_j(y'_j))$, we have
\[
 \ind_{A_j}(\pi(x))=\ind_{E_j}(y'_j).
\]

For $y\in\dom\varphi_j$,
\[
 y\in E_j\quad\Longleftrightarrow\quad
 \begin{cases}
  \varphi_j(y)\leqslant8,\\
  h_j(1-u_j\cdot v)\varphi_j(y)+v\cdot J_jy\leqslant d_v(p_j)
  &\text{for all }v\in U_{h_j}.
 \end{cases}
\]
Since $\Gamma_j$ is compact and convex, $\varphi_j$ is lower semicontinuous and convex on its compact domain. Thus $E_j$ is compact and convex, as $1-u_j\cdot v\geqslant0$. Moreover, $p_j\in A_j$ and the estimate $|y|\leqslant2\max\{1,t\}$ from Step 1 imply $0\in E_j\subseteq16B^2$. Passing to a further subsequence, we have $E_j\to E$.

Assume $y\in E$. Since $E_j\to E$, there exist $y_j\in E_j$ with $y_j\to y$. Along a subsequence, $t_j=\varphi_j(y_j)\to t\in[0,8]$. Since $(y_j,t_j)\in\Gamma_j$ and $\Gamma_j\to\Gamma$ locally, we have $(y,t)\in\Gamma$, and hence $\varphi(y)\leqslant t\leqslant8$. Moreover,
\[
 \partial M\ni x_j(y_j,t_j)=p_j+J_jy_j-h_jt_ju_j\to p+J_0y\in\partial M.
\]

If $y\notin\partial E$, then convexity, $E_j\to E$ and $y'_j\to y$ imply that, for sufficiently large $j$,
\[
 y'_j\in E_j\quad\Longleftrightarrow\quad y\in E.
\]
Since $\HH^2(\partial E)=0$, it follows that, for almost every $(y,t)\in\inter\Gamma$,
\[
 \ind_{A_j}(\pi(x))=\ind_{E_j}(y'_j)\to\ind_E(y).
\]

\textbf{Step 4.} Prove that $\frac{I_{h_j}(A_j)}{b_j}\to0$ along the chosen subsequence.

With $x=x_j(y,t)$, define
\begin{align*}
 \psi_j(y,t)&=\ind_{A_j}(\pi(x))\,\psi(\pi(x))\,k\!\left(\frac{\delta(x)}{h_j}\right),
 &&\text{for almost every }(y,t)\in\inter\Gamma_j,\\
 \psi_\infty(y,t)&=\psi(p+J_0y)k(t-\varphi(y)),
 &&\text{for }y\in E,\ t>\varphi(y).
\end{align*}
Extend $\psi_j$, $\psi_j\nu(\pi(x))$ and $\psi_j\mathcal A_{h_j}(\nu(\pi(x)))$ by zero outside $\inter\Gamma_j$, and $\psi_\infty$ by zero outside its domain.
Since $dx=h_jb_j\,dy\,dt$, it follows that
\[
 \frac{I_{h_j}(A_j)}{b_j}
 =\int_{\inter\Gamma_j}\psi_j(y,t)\Bigl(\nu(\pi(x))\cdot X_j(y,t)
 -\mathcal A_{h_j}\bigl(\nu(\pi(x))\bigr)\Bigr)\,dy\,dt.
\]

Since $|\psi_j|\leqslant\|\psi\|_\infty\|k\|_\infty$ and $|\mathcal A_{h_j}|\leqslant R_0$, the dominated convergence theorem applied to the almost everywhere limits in Steps 1 and 3 yields, for each integer $m\geqslant1$,
\begin{alignat*}{2}
 \psi_j\,\nu(\pi(x))&\to\psi_\infty u &\quad&\text{in }L^2(Q_m;\R^3),\\
 \psi_j\,\mathcal A_{h_j}\bigl(\nu(\pi(x))\bigr)&\to\psi_\infty a_\infty &\quad&\text{in }L^1(Q_m).
\end{alignat*}
Since $X_j\rightharpoonup X_\infty$ in $L^2(Q_m;\R^3)$, it follows that
\[
 \int_{Q_m}\Bigl(\bigl(\psi_j\nu(\pi(x))\bigr)\cdot X_j-\psi_j\mathcal A_{h_j}\bigl(\nu(\pi(x))\bigr)\Bigr)\,dy\,dt
 \to\int_{Q_m}\psi_\infty(u\cdot X_\infty-a_\infty)\,dy\,dt.
\]

For $\pi(x)\in A_j$, we have
\[
 h_jt=d_{u_j}(x)\leqslant d_{u_j}(\pi(x))+\delta(x)\leqslant8h_j+\delta(x).
\]
Hence
\[
 |\psi_j(y,t)|\leqslant\|\psi\|_\infty a_1e^{8a_0}e^{-a_0t}.
\]
The same estimate holds for $\psi_\infty$. Since $|\mathcal A_{h_j}|,|a_\infty|\leqslant R_0$, we may let $m\to\infty$ by \eqref{eq:rescaled-cap-tail} with $v=0$ and $\rho=a_0$. Substituting $s=t-\varphi(y)$ and using \eqref{eq:weighted-normal} and $\int_0^\infty k(s)\,ds=1$, we obtain
\[
 \lim_{j\to\infty}\frac{I_{h_j}(A_j)}{b_j}
 =\int_E\psi(p+J_0y)\int_0^\infty k(s)
 \bigl(u\cdot X_\infty(y,\varphi(y)+s)-a_\infty\bigr)\,ds\,dy=0.
\]

Since $u_j$ attains the maximum at $h_j$, \eqref{eq:detbudget} implies
\[
 0\leqslant\max_{u\in U_{h_j}}\frac{h_j|I_{h_j}(A_{h_j}(u))|}{V(C(u,h_j))}
 =\frac{h_j|I_{h_j}(A_j)|}{V(C_j)}
 \leqslant6\,\frac{|I_{h_j}(A_j)|}{b_j}\to0.
\]
Every sequence $h_j\to0^+$ has such a subsequence, which yields the assertion.
\end{proof}

\begin{lemma}\label{prop:localization}
We have
\begin{equation}\label{eq:weighted-collar-energy}
 \sup_{h>0}\int_{\partial M}\int_0^\infty k(s)|w_{M,h}(p,s)|^2\,ds\,d\HH^2(p)<\infty.
\end{equation}
Moreover, as $h\to0^+$,
\begin{equation}\label{eq:localization}
 \int_0^\infty k(s)\nu_M\cdot w_{M,h}(\cdot,s)\,ds-\mathcal A_{M,h}\circ\nu_M
 \rightharpoonup0\quad\text{in }L^2(\partial M).
\end{equation}
\end{lemma}
\begin{proof}
Write $w_h=w_{M,h}$, $\vartheta_h=\vartheta_{M,h}$ and $\mathcal A_h=\mathcal A_{M,h}$. From $k(s)\leqslant a_0a_1\int_s^\infty e^{-a_0t}\,dt$, Fubini's theorem and \eqref{eq:collar-energy}, it follows that
\begin{align*}
 \int_{\partial M}\int_0^\infty k(s)|w_h(p,s)|^2\,ds\,d\HH^2(p)
 &\leqslant a_0a_1\int_0^\infty e^{-a_0t}\int_{\partial M}\int_0^t |w_h(p,s)|^2\,ds\,d\HH^2(p)\,dt\\
 &\leqslant c\int_0^\infty te^{-a_0t}\,dt<\infty.
\end{align*}
This proves \eqref{eq:weighted-collar-energy}. By the Cauchy--Schwarz inequality and $\int_0^\infty k(s)\,ds=1$,
\[
 \sup_{h>0}\left\|\int_0^\infty k(s)w_h(\cdot,s)\,ds\right\|_{L^2(\partial M;\R^3)}<\infty.
\]

For each Borel set $A\subseteq\partial M$, \eqref{eq:collar-pushforward} and the definition of $w_h$ yield
\[
 I_h(A)=\int_A\psi(p)\int_0^\infty k(s)
 \bigl(\nu_M(p)\cdot w_h(p,s)-\mathcal A_h(\nu_M(p))\vartheta_h(p,s)\bigr)\,ds\,d\HH^2(p).
\]
Since $0\leqslant\vartheta_h\leqslant1$ and $|\mathcal A_h|\leqslant R_0$, it follows that
\[
 |I_h(A)|\leqslant\|\psi\|_\infty\bigl(c\sqrt{\HH^2(A)}+R_0\HH^2(A)\bigr)
 \leqslant c_\psi\sqrt{\HH^2(A)}.
\]
Since $\int_0^\infty k(s)\,ds=1$ and $0\leqslant\vartheta_h\leqslant1$, for $R>0$ we have
\[
 \left\|\int_0^\infty k(s)\vartheta_h(\cdot,s)\,ds-1\right\|_{L^1(\partial M)}
 \leqslant \|k\|_\infty\|\vartheta_h-1\|_{L^1(\partial M\times(0,R))}
 +\HH^2(\partial M)\int_R^\infty k(s)\,ds.
\]
By \eqref{eq:collar-density}, letting $h\to0^+$ and then $R\to\infty$, we obtain
\[
 \int_{\partial M}\psi(p)\Bigl(\int_0^\infty k(s)\nu_M(p)\cdot w_h(p,s)\,ds
 -\mathcal A_h(\nu_M(p))\Bigr)\,d\HH^2(p)=I_h(\partial M)+o(1).
\]

Fix $r>0$ with $\Sigma_r\ne\varnothing$. By \eqref{eq:cap-budget} and the definition of $A_h(u)$, for sufficiently small $h>0$ there exists a finite $U_h\subseteq\nu_M(\Sigma_r)$ such that
\[
 \Sigma_r\subseteq\partial M\cap\bigcup_{u\in U_h}C(u,8h)
 =\bigcup_{u\in U_h}A_h(u),\qquad
 \sum_{u\in U_h}V(C(u,h))\leqslant c_Mh.
\]
Uniqueness of the outer normal on $\Sigma_r$ gives $\min_{\Sigma_r}(d_u-d_v)<0<\max_{\Sigma_r}(d_u-d_v)$ for distinct $u,v\in U_h$. Hence the plane $P=\{d_u=d_v\}$ meets $\inter M$, and
\[
 \HH^2\bigl(A_h(u)\cap A_h(v)\bigr)\leqslant\HH^2\bigl(\partial_P(M\cap P)\bigr)=0.
\]

With $A=\partial M\setminus\bigcup_{u\in U_h}A_h(u)$, the estimate $|I_h(A)|\leqslant c_\psi\sqrt{\HH^2(A)}$ and \eqref{eq:cap-budget} yield
\begin{align*}
 |I_h(\partial M)|
 &\leqslant\sum_{u\in U_h}|I_h(A_h(u))|
 +c_\psi\sqrt{\HH^2(\partial M\setminus\Sigma_r)}\\
 &\leqslant c_M\max_{u\in U_h}\frac{h|I_h(A_h(u))|}{V(C(u,h))}
 +c_\psi\sqrt{\HH^2(\partial M\setminus\Sigma_r)}.
\end{align*}
Since $U_h\subseteq\nu_M(\Sigma_r)$, the maximum tends to zero as $h\to0^+$ by Lemma~\ref{lem:cap-localization}. Letting $r\to0^+$ and using Lemma~\ref{lem:collar}, we conclude that $I_h(\partial M)\to0$ as $h\to0^+$.

Thus \eqref{eq:localization} holds against each $\psi\in C(\partial M)$. By the Cauchy--Schwarz estimate above and $|\mathcal A_h|\leqslant R_0$, the left-hand side of \eqref{eq:localization} is bounded in $L^2(\partial M)$. The assertion follows by the density of $C(\partial M)$ in $L^2(\partial M)$.
\end{proof}

Recall that $\mathcal{A}_{K,h}$ is defined by \eqref{eq:radial-average}.

\begin{theorem}\label{thm:selector}
Suppose that $K,L\in\mathcal K^3$ satisfy $g_K=g_L$. Then there exists an even Lipschitz function $\tau:\mathbb S^2\to[-1,1]$ such that $S_L^{\mathrm o}=\tau S_K^{\mathrm o}$. Moreover, on $\supp|S_K^{\mathrm o}|$, $\tau^2=1$ and $\mathcal{A}_{K,h}\to h_L^{\mathrm o}+\tau h_L^{\mathrm e}$ uniformly as $h\to0^+$.
\end{theorem}
\begin{proof}
\textbf{Step 1.} For each sequence $h_j\to0^+$, we prove that along a subsequence
\begin{equation}\label{eq:radial-structure}
 \mathcal A_{K,h_j}\to h_L^{\mathrm o}+\tau h_L^{\mathrm e},\qquad
 \mathcal A_{L,h_j}\to h_K^{\mathrm o}+\tau h_K^{\mathrm e}
\end{equation}
uniformly on $\mathbb S^2$ for some even Lipschitz function $\tau:\mathbb S^2\to[-1,1]$.

By $|\mathcal A_{M,h}|\leqslant R_0$, \eqref{eq:radial-lipschitz} and the Arzel\`a--Ascoli theorem, there exists a subsequence along which $\mathcal A_{K,h_j}\to\mathcal A_K$ and $\mathcal A_{L,h_j}\to\mathcal A_L$ uniformly on $\mathbb S^2$, with both limits Lipschitz.

For fixed $u\in\mathbb S^2$, \eqref{eq:laplace-support} with $r=\frac{\rho}{h}$ implies that $h\log Z_M(\frac{\rho u}{h})\to\rho h_M(u)$ uniformly on the compact set $\supp\chi'\subseteq(0,\infty)$ as $h\to0^+$. Integrating against $-\chi'(\rho)\,d\rho$ and then integrating by parts, we obtain
\begin{equation}\label{eq:integrated-laplace-limit}
 -h\int_0^\infty\chi'(\rho)\log Z_M\!\left(\frac{\rho u}{h}\right)\,d\rho
 \to-h_M(u)\int_0^\infty\rho\chi'(\rho)\,d\rho=h_M(u).
\end{equation}

Observe that the right-hand side of \eqref{eq:potential-parity} is even in $\eta$. Integrating \eqref{eq:potential-parity} at $\eta=\frac{\rho u}{h_j}$ against $-h_j\chi'(\rho)\,d\rho$ and letting $j\to\infty$, we obtain from \eqref{eq:radial-by-parts} and \eqref{eq:integrated-laplace-limit} that
\[
 \mathcal A_K-h_L=\mathcal A_L-h_K=\mathcal A_K^{\mathrm e}-h_L^{\mathrm e}.
\]

Since $K-K=\supp g_K=\supp g_L=L-L$, we have $h_K^{\mathrm e}=h_L^{\mathrm e}=\frac12 h_{K-K}>0$ on $\mathbb S^2$. Thus $\tau=\frac{\mathcal A_K^{\mathrm e}}{h_L^{\mathrm e}}$ is even and Lipschitz, and \eqref{eq:radial-structure} follows. Since $D_K(\eta)\in L$ by \eqref{eq:gradient-fields}, \eqref{eq:radial-average} gives $-h_L(-u)\leqslant\mathcal A_{K,h_j}(u)\leqslant h_L(u)$. Letting $j\to\infty$, we obtain $|\tau|h_L^{\mathrm e}=|\mathcal A_K-h_L^{\mathrm o}|\leqslant h_L^{\mathrm e}$, and hence $|\tau|\leqslant1$.

\vskip 3pt
\textbf{Step 2.} We prove that $S_L^{\mathrm o}=\tau S_K^{\mathrm o}$ and that $\tau$ is unique on $\supp|S_K^{\mathrm o}|$.

By \eqref{eq:weighted-collar-energy}, there exists a further subsequence along which, for $M=K,L$,
\[
 w_{M,h_j}\rightharpoonup w_M\quad\text{in }L^2\bigl(\partial M\times(0,\infty),k(s)\,d\HH^2(p)\,ds;\R^3\bigr).
\]
Since $\inf_{0<s<R}k(s)\geqslant a_0e^{-a_1R}>0$ for $R>0$, we also have
\[
 w_{M,h_j}\rightharpoonup w_M\quad\text{in }L^2(\partial M\times(0,R);\R^3).
\]

For odd $\psi\in C(\mathbb S^2)$, $F(u)=\psi(u)u$ is even. Taking $\psi\circ\nu_M$ as the test function in \eqref{eq:localization} and using \eqref{eq:radial-structure}, \eqref{eq:collar-even} and $\int_0^\infty k(s)\,ds=1$, we obtain for $(M,N)=(K,L)$ or $(L,K)$
\begin{align*}
 \int_{\mathbb S^2}\psi\mathcal A_M\,dS_M
 &=\int_0^\infty k(s)\int_{\partial M}F(\nu_M(p))\cdot w_M(p,s)\,d\HH^2(p)\,ds\\
 &=\int_{\partial N}F(\nu_N(p))\cdot p\,d\HH^2(p)
 =\int_{\mathbb S^2}\psi h_N\,dS_N.
\end{align*}
Since this identity holds for every odd $\psi\in C(\mathbb S^2)$, we have $(\mathcal A_M S_M)^{\mathrm o}=(h_N S_N)^{\mathrm o}$. By \eqref{eq:radial-structure} and $S_M^{\mathrm e}=S_N^{\mathrm e}$ from Lemma~\ref{lem:invariants}, it follows that
\begin{align*}
 0=h_N^{\mathrm o}(S_M^{\mathrm e}-S_N^{\mathrm e})
    +h_N^{\mathrm e}(\tau S_M^{\mathrm o}-S_N^{\mathrm o})=h_N^{\mathrm e}(\tau S_M^{\mathrm o}-S_N^{\mathrm o}).
\end{align*}
Since $h_N^{\mathrm e}>0$, the two choices of $(M,N)$ give
\[
 S_L^{\mathrm o}=\tau S_K^{\mathrm o},\qquad
 S_K^{\mathrm o}=\tau S_L^{\mathrm o}=\tau^2 S_K^{\mathrm o}.
\]
By continuity, $\tau^2=1$ on $\supp|S_K^{\mathrm o}|$, and hence $|S_L^{\mathrm o}|=|\tau|\,|S_K^{\mathrm o}|=|S_K^{\mathrm o}|$.

If $\widetilde\tau\in C(\mathbb S^2)$ also satisfies $S_L^{\mathrm o}=\widetilde\tau S_K^{\mathrm o}$, then $\widetilde\tau=\tau$ almost everywhere with respect to $|S_K^{\mathrm o}|$ and, by continuity, on $\supp|S_K^{\mathrm o}|$. By \eqref{eq:radial-structure}, every sequence $h_j\to0^+$ therefore has a subsequence along which $\mathcal A_{K,h_j}\to h_L^{\mathrm o}+\tau h_L^{\mathrm e}$ uniformly on this support. This completes the proof.
\end{proof}

\vskip 25pt
\section{\bf Proof of Theorem~\ref{thm:main}}\label{sec:global-orientation}
\vskip 5pt

\begin{lemma}\label{prop:axis-drift}
Let $K,L\in\mathcal K^3$ satisfy $g_K=g_L$. If there exist $u_1,u_2\in\mathbb S^2$ with $u_1\neq \pm u_2$ such that $S_L^{\mathrm o}(\{u_j\})=S_K^{\mathrm o}(\{u_j\})\ne0$ for $j=1,2$, then $L$ is a translate of $K$.
\end{lemma}
\begin{proof}
\textbf{Step 1.} Fix $u\in\{u_1,u_2\}$ and let $\beta$ be as in \eqref{eq:factorization}. We prove that for some $R>0$ and all sufficiently small $\kappa\in\C^3$ with $\kappa\cdot u=0$, $\beta(\kappa+zu)\ne0$ whenever $|z|\geqslant R$.

By \eqref{eq:factorization}, we have
\[
 \widehat{\ind}_K=\alpha\beta,\qquad
 \widehat{\ind}_{-L}=(\widehat{\ind}_L)^-=(\alpha\beta^-)^-=\alpha^-\beta .
\]
Hence
\[
 \beta(\kappa+zu)=0
 \quad\Longrightarrow\quad
 \widehat{\ind}_K(\kappa+zu)=\widehat{\ind}_{-L}(\kappa+zu)=0.
\]

Since $K-K=\supp g_K=\supp g_L=L-L$, it follows that
\[
 d:=h_K(u)+h_K(-u)=h_L(u)+h_L(-u).
\]
For $M\in\{K,-L\}$, write
\[
 A_M(s)=\vol_2\bigl(M\cap\{x:u\cdot x=h_M(u)-s\}\bigr),
 \qquad\text{for }0\leqslant s\leqslant d.
\]
Since $A_M(0)=S_M(\{u\})$ and $A_M(d)=S_M(\{-u\})$, Lemma~\ref{lem:invariants} and the hypothesis imply
\[
 (A_K(0),A_K(d))=(A_{-L}(d),A_{-L}(0))=:(s_+,s_-),
\]
where $s_+-s_-=2S_K^{\mathrm o}(\{u\})\ne0$.

For $\kappa\in\C^3$ with $\kappa\cdot u=0$ and $z\in\C$, write
\[
 E_M(\kappa,z)=iz e^{izh_M(u)}\widehat{\ind}_M(\kappa+zu).
\]
By Brunn's concavity theorem and the upper semicontinuity of $A_M$ at $0$ and $d$, $\sqrt{A_M}$ is concave and continuous on $[0,d]$. Hence both $\sqrt{A_M}$ and $A_M$ are absolutely continuous on $[0,d]$. By Fubini's theorem and integration by parts, we have
\[
 E_M(0,z)=iz\int_0^d e^{izs}A_M(s)\,ds=A_M(d)e^{idz}-A_M(0)-\int_0^d e^{izs}A'_M(s)\,ds.
\]

Write $m(z)=\max_{0\leqslant s\leqslant d}|e^{izs}|=\max\{1,|e^{idz}|\}$. For $g\in C_c^1(0,d)$ and $z\ne0$, integration by parts gives
\[
 \frac{1}{m(z)}\left|\int_0^d e^{izs}A'_M(s)\,ds\right|
 \leqslant\|A'_M-g\|_{L^1(0,d)}+\frac{\|g'\|_{L^1(0,d)}}{|z|}.
\]
Since $C_c^1(0,d)$ is dense in $L^1(0,d)$, it follows that
\[
 E_M(0,z)=A_M(d)e^{idz}-A_M(0)+o(m(z)),\qquad\text{as }|z|\to\infty.
\]
Since $\|(e^{idz},1)\|_\infty=\|(1,e^{idz})\|_\infty=m(z)$, we have
\begin{equation}\label{eq:axis-origin-lower}
 \begin{aligned}
 \max\{|E_K(0,z)|,|E_{-L}(0,z)|\}
 &=\bigl\|s_-(e^{idz},1)-s_+(1,e^{idz})\bigr\|_\infty+o(m(z))\\
 &\geqslant \bigl(|s_+-s_-|+o(1)\bigr)m(z),\qquad\text{as }|z|\to\infty.
 \end{aligned}
\end{equation}

For $y\in M|u^\perp$, write
\[
 [a_y,b_y]=\{s\in\R:y+(h_M(u)-s)u\in M\}\subseteq[0,d].
\]
Since $\kappa\cdot u=0$, integration first in $s$ yields
\[
 E_M(\kappa,z)-E_M(0,z)
 =\int_{M|u^\perp}(e^{-i\kappa\cdot y}-1)(e^{izb_y}-e^{iza_y})\,dy.
\]
By the definition of $m(z)$ and the compactness of $M|u^\perp$, we have
\begin{equation}\label{eq:axis-transverse-error}
 \sup_{z\in\C}\frac{|E_M(\kappa,z)-E_M(0,z)|}{m(z)}
 \leqslant2\int_{M|u^\perp}|e^{-i\kappa\cdot y}-1|\,dy\to0
 \qquad\text{as }\kappa\to0.
\end{equation}
Since $s_+\ne s_-$, \eqref{eq:axis-origin-lower} and \eqref{eq:axis-transverse-error} imply that there exist $R>0$ and an open ball $Z$ centered at $0$ in $\{\kappa\in\C^3:\kappa\cdot u=0\}$ such that, for $\kappa\in Z$ and $|z|\geqslant R$,
\[
 \max_{M\in\{K,-L\}}|E_M(\kappa,z)|\geqslant\frac12|s_+-s_-|m(z)>0.
\]
Thus $\beta(\kappa+zu)\ne0$ for $\kappa\in Z$ and $|z|\geqslant R$.

\vskip 3pt
\textbf{Step 2.} Prove that $\beta(\zeta+wu)\beta(\zeta-wu)$ is a polynomial in $w$ of degree bounded independently of $\zeta\in\C^3$.

By Step~1 and the argument principle, the number of zeros of $z\mapsto\beta(\kappa+zu)$ in $\C$, counted with multiplicity, is
\[
 \frac{1}{2\pi i}\int_{|z|=R}
 \frac{u\cdot\nabla\beta(\kappa+zu)}{\beta(\kappa+zu)}\,dz,\qquad\text{for }\kappa\in Z.
\]
Since this integral is continuous and integer-valued on the connected set $Z$, the number of zeros is constant, say $N$.

By Lemma~\ref{prop:factor} (i), $z\mapsto\beta(\kappa+zu)$ has finite exponential type for $\kappa\in Z$. Hadamard's factorization theorem~\cite[Lecture~4, Theorem~1]{Levin} therefore yields
\[
 \beta(\kappa+zu)=e^{a_\kappa z}R_\kappa(z),\qquad\text{for }z\in\C,
\]
where $a_\kappa\in\C$ and $R_\kappa$ is a polynomial of degree $N$.

For $\zeta\in\C^3$ and $w\in\C$, write $\beta_u(\zeta,w)=\beta(\zeta+wu)\beta(\zeta-wu)$. Then for $\kappa\in Z$ and $z,w\in\C$,
\[
 \beta_u(\kappa+zu,w)=e^{2a_\kappa z}R_\kappa(z+w)R_\kappa(z-w).
\]
Hence
\[
 \partial_w^{2N+1}\beta_u(\zeta,w)=0,\qquad\text{for }\zeta\in Z+\C u,\ w\in\C.
\]
Since $Z+\C u$ is open in $\C^3$, the identity theorem implies that this equality holds throughout $\C^3\times\C$.

\vskip 3pt
\textbf{Step 3.} Write $H=h_L-h_K$. We prove that
\begin{equation}\label{eq:axis-drift}
 H(x+su)=H(x)+sH(u),\qquad\text{for }x\in\R^3,\ s\in\R.
\end{equation}

Fix $x\in\R^3$. For $j\in\mathbb N$, write $P_j(w)=\beta_u(ijx,ijw)$ and $Q_j(w)=\beta_u(-ijx,-ijw)$. By Step~2, both are polynomials of degree at most $2N$. Since $Z_K(\eta)=\alpha(i\eta)\beta(i\eta)>0$, it follows from \eqref{eq:factorization} that
\[
 \frac{\beta(-i\eta)}{\beta(i\eta)}=\frac{Z_L(\eta)}{Z_K(\eta)}>0,\qquad\text{for }\eta\in\R^3.
\]
Taking $\eta=j(x\pm su)$, we obtain
\[
 \frac{Q_j(s)}{P_j(s)}
 =\prod_{\sigma=\pm1}\frac{Z_L\bigl(j(x+\sigma su)\bigr)}{Z_K\bigl(j(x+\sigma su)\bigr)}>0,\qquad\text{for }s\in\R.
\]

For a polynomial $p$, write $\|p\|$ for the Euclidean norm of its coefficient vector. Since the unit sphere in $\C^{2N+1}$ is compact, there is a subsequence, still indexed by $j$, along which
\[
 \frac{P_j}{\|P_j\|}\to P,\qquad \frac{Q_j}{\|Q_j\|}\to Q,\qquad
 \|P\|=\|Q\|=1.
\]
For $s,t\in\R$ with $P(s)Q(s)P(t)Q(t)\ne0$, we have
\[
 \frac{Q_j(s)P_j(t)}{P_j(s)Q_j(t)}\to\frac{Q(s)P(t)}{P(s)Q(t)}>0.
\]
By \eqref{eq:laplace-support} and the product formula for $\frac{Q_j}{P_j}$, it follows that
\[
 H(x+su)+H(x-su)-H(x+tu)-H(x-tu)=\lim_{j\to\infty}\frac1j\log\frac{Q_j(s)P_j(t)}{P_j(s)Q_j(t)}=0.
\]
Since $PQ$ has only finitely many real zeros, the continuity of $H$ implies
\[
 H(x+su)+H(x-su)=H(x+tu)+H(x-tu),\qquad\text{for }s,t\in\R.
\]
Taking $t=0$, we obtain
\[
 H(x+su)+H(x-su)=2H(x),\qquad\text{for }x\in\R^3,\ s\in\R.
\]

It follows by continuity that $s\mapsto H(x+su)$ is affine. By the positive homogeneity and continuity of $H$, the slope of this affine function is
\[
 \lim_{t\to\infty}\frac{H(x+tu)-H(x)}{t}
 =\lim_{t\to\infty}\left(H\!\left(u+\frac{x}{t}\right)-\frac{H(x)}{t}\right)=H(u).
\]
This proves \eqref{eq:axis-drift}.

Extend $u_1,u_2$ to a basis $u_1,u_2,u_3$ of $\R^3$. Since $K-K=L-L$, it follows that $H$ is odd. Thus $H(tu_3)=tH(u_3)$ for $t\in\R$ by positive homogeneity. For $t_1,t_2,t_3\in\R$, applying \eqref{eq:axis-drift} in the directions $u_1$ and $u_2$ yields
\[
 H(t_1u_1+t_2u_2+t_3u_3)
 =t_1H(u_1)+t_2H(u_2)+H(t_3u_3)
 =\sum_{j=1}^3t_jH(u_j).
\]
Since $H$ is linear, there exists $a\in\R^3$ such that $h_L(x)=h_K(x)+a\cdot x=h_{K+a}(x)$ for $x\in\R^3$. Hence $L=K+a$.
\end{proof}

\begin{proof}[Proof of Theorem~\ref{thm:main}]
	\ 
	
\textbf{Step 1.} Suppose $g_K=g_L$. Write $\mu=|S_K^{\mathrm o}|$ and let $\tau$ be as in Theorem~\ref{thm:selector}. Since $S_L^{\mathrm o}=\tau S_K^{\mathrm o}$ and $\tau^2=1$ on $\supp\mu$, we have $|S_L^{\mathrm o}|=|\tau|\mu=\mu$. Define
\[
 U_\pm=\{u\in\supp\mu:\tau(u)=\pm1\}.
\]
Then $U_+\cup U_-=\supp\mu$ and $U_+\cap U_-=\varnothing$. Since $\mu$ and $\tau$ are even, $U_\pm=-U_\pm$.

Let $u\in U_+$ and $v\in U_-$. We prove that $F_L(u)\cap F_L(v)\ne\varnothing$.

By \eqref{eq:gradient-fields}, $\nabla\zeta_K(\R^3)\subseteq L$. Thus for $x,y\in\R^3$,
\[
 \zeta_K(x)-\zeta_K(y)=\int_0^1\nabla\zeta_K\bigl(y+s(x-y)\bigr)\cdot(x-y)\,ds\leqslant h_L(x-y).
\]
For $t>0$, define
\[
 f(t)=\int_0^\infty\frac{\chi(\rho)}{\rho}
 \bigl(\zeta_K(t\rho u)-\zeta_K(-t\rho v)\bigr)\,d\rho.
\]
Since $\chi\geqslant0$ and $\int_0^\infty\chi(\rho)\,d\rho=1$, we have
\[
 f(t)\leqslant\int_0^\infty\frac{\chi(\rho)}{\rho}h_L(t\rho(u+v))\,d\rho=t h_L(u+v).
\]
Moreover, since $-v\in U_-$, \eqref{eq:gradient-fields}, \eqref{eq:radial-average} and Theorem~\ref{thm:selector} imply
\[
 f'(t)=\mathcal A_{K,\frac1t}(u)-\mathcal A_{K,\frac1t}(-v)
 \to h_L(u)+h_L(v)\qquad\text{as }t\to\infty.
\]
Hence by L'H\^opital's rule and the subadditivity of $h_L$,
\[
 h_L(u)+h_L(v)=\lim_{t\to\infty}\frac{f(t)}{t}
 \leqslant h_L(u+v)\leqslant h_L(u)+h_L(v).
\]
Since $u\in U_+$ and $-v\in U_-$, we have $u+v\ne0$. Hence
\begin{equation}\label{eq:crossed-face-intersections}
 \varnothing\ne F_L(u+v)=F_L(u)\cap F_L(v),\qquad\text{for }u\in U_+,\ v\in U_-.
\end{equation}

\textbf{Step 2.} If $\mu(U_+)\mu(U_-)=0$, then $S_L^{\mathrm o}=S_K^{\mathrm o}$ or $S_L^{\mathrm o}=-S_K^{\mathrm o}$, and the conclusion follows from Lemma~\ref{lem:invariants}. Suppose now that $\mu(U_+),\mu(U_-)>0$. To apply Lemma~\ref{prop:axis-drift} to $(K,L)$ or $(K,-L)$, it suffices to find two atoms $u_1,u_2$ of $\mu$ such that $u_2\ne\pm u_1$ and $\tau(u_1)=\tau(u_2)$.

Let $\mathcal N_L$ be the countable set of facet normals of $L$ and their antipodes. If $U_-\subseteq\mathcal N_L$, then $\mu|_{U_-}$ is purely atomic. Otherwise fix $v\in U_-\setminus\mathcal N_L$. Since $\dim F_L(\pm v)\leqslant1$, we may write $F_L(v)=[a_0,a_1]$ and $F_L(-v)=[b_0,b_1]$.

Write $E=U_+\setminus\mathcal N_L$. For $u\in E$, \eqref{eq:crossed-face-intersections} implies $F_L(u)\cap[a_0,a_1]\ne\varnothing$ and $F_L(u)\cap[b_0,b_1]\ne\varnothing$. Hence for some $i,j\in\{0,1\}$,
\[
 h_L(u)=\max_{k=0,1}u\cdot a_k=u\cdot a_i=\max_{k=0,1}u\cdot b_k=u\cdot b_j.
\]
Thus $a_i,b_j\in F_L(u)$. Since $v\cdot(a_i-b_j)=h_L(v)+h_L(-v)>0$ and $\dim F_L(u)\leqslant1$, we have
\[
 F_L(u)\subseteq\operatorname{aff}\{a_i,b_j\},\qquad
 \nu_L^{-1}(E)\subseteq\bigcup_{i,j=0}^1\operatorname{aff}\{a_i,b_j\}.
\]
Since $E=-E$ and $\mu=|S_L^{\mathrm o}|\leqslant S_L^{\mathrm e}$, it follows that
\[
 \mu(E)\leqslant S_L^{\mathrm e}(E)=S_L(E)=\HH^2\bigl(\nu_L^{-1}(E)\bigr)=0.
\]
Thus $\mu|_{U_+}$ is concentrated on the countable set $\mathcal N_L$. In either case, $\mu|_U$ is purely atomic for some $U\in\{U_+,U_-\}$.

Since $S_L^{\mathrm o}=\tau S_K^{\mathrm o}$, we have $S_K^{\mathrm o}\pm S_L^{\mathrm o}=2\,S_K^{\mathrm o}|_{U_\pm}$. By the oddness of $w\mapsto w$ and the divergence theorem, it follows that
\[
 2\int_{U_\pm}w\,dS_K^{\mathrm o}(w)
 =\int_{\mathbb S^2}w\,d(S_K\pm S_L)(w)=0.
\]
Since $\mu(U)>0$, it contains an atom $u_1$. As $U=-U$ and $S_K^{\mathrm o}$ is odd, we have
\[
 \int_{U\setminus\{\pm u_1\}}w\,dS_K^{\mathrm o}(w)
 =-2u_1S_K^{\mathrm o}(\{u_1\})\ne0.
\]
Thus $\mu\bigl(U\setminus\{\pm u_1\}\bigr)>0$. Since $\mu|_U$ is purely atomic, $U\setminus\{\pm u_1\}$ contains an atom $u_2$.

Replacing $L$ by $-L$ if $U=U_-$, we have $g_K=g_L$ and
\[
 S_L^{\mathrm o}(\{u_j\})=S_K^{\mathrm o}(\{u_j\})\ne0,\qquad\text{for }j=1,2.
\]
The conclusion follows from Lemma~\ref{prop:axis-drift}.
\end{proof}

\vskip 25pt
\bibliographystyle{amsplain}

\end{document}